\documentclass[preprint,10pt,number,sort&compress,nopreprintline]{elsarticle}
\usepackage[T1]{fontenc}
\usepackage{lmodern}
\usepackage{microtype}
\usepackage{amsmath,amssymb,amsthm,booktabs,xcolor}
\usepackage{tikz}
\usepackage{etoolbox}
\usepackage[hidelinks,bookmarksnumbered=true]{hyperref}
\journal{Journal of Combinatorial Theory, Series B}
\makeatletter
\patchcmd{\emailauthor}{\ttfamily\expandafter\strip@prefix\meaning\@@tmp}
  {[\texttt{#1}]}{}{}
\makeatother

\definecolor{linkblue}{RGB}{23,71,99}
\tikzset{
  mwgraph/.style={line cap=round,line join=round,font=\small},
  mwP/.style={line width=.8pt,draw=black},
  mwR/.style={line width=1pt,draw=linkblue,dash pattern=on 3pt off 1.65pt},
  mwcut/.style={line width=1.05pt,draw=linkblue},
  mwregion/.style={fill=linkblue!6,draw=linkblue!68,line width=.55pt},
  mwpoint/.style={circle,fill=black,inner sep=0pt,minimum size=3.6pt},
  mwterminal/.style={circle,draw=black,fill=white,inner sep=0pt,
    line width=.65pt,minimum size=4.2pt}
}
\newcommand{\mwpanel}[4]{%
  \begin{scope}[shift={(#1,#2)}]
    \coordinate (t0) at (-1.16,.61);  \coordinate (t1) at (-1.16,-.61);
    \coordinate (t2) at (1.16,.61);   \coordinate (t3) at (1.16,-.61);
    \coordinate (l) at (-.49,0);     \coordinate (r) at (.49,0);
    \coordinate (v) at (0,0);
    #4
    \foreach \i/\side in {0/left,1/left,2/right,3/right}{
      \node[mwterminal] at (t\i) {};
      \node[\side,inner sep=3.8pt,font=\footnotesize] at (t\i) {$\i$};
    }
    \node[inner sep=0pt] at (0,-1.02) {#3};
  \end{scope}}
\newcommand{\mwtwocentres}[2]{%
  \draw[mwP] (t0)--(l)--(t1) (r)--(t2);
  \draw[#1] (l)--(r);
  \draw[#2] (r)--(t3);
  \node[mwpoint] at (l) {}; \node[mwpoint] at (r) {};}
\theoremstyle{plain}
\hypersetup{hidelinks,pdfauthor={Jungang Chen},pdftitle={The multiplicative Merino-Welsh inequality for graphs of minimum degree at least three}}
\newtheorem{theorem}{Theorem}
\newtheorem{lemma}[theorem]{Lemma}
\newtheorem{proposition}[theorem]{Proposition}
\newtheorem{corollary}[theorem]{Corollary}
\newcommand{\diag}{\operatorname{diag}}
\newcommand{\adj}{\operatorname{adj}}
\newcommand{\PP}{\mathsf P}
\newcommand{\RR}{\mathsf R}
\newcommand{\va}{\mathbf a}
\newcommand{\vc}{\mathbf c}
\newcommand{\vb}{\mathbf b}
\newcommand{\vA}{\mathbf A}
\newcommand{\vC}{\mathbf C}
\newcommand{\vT}{\mathbf T}
\newcommand{\trans}{^{\mathsf T}}
\newcommand{\subcase}[1]{\par\smallskip\noindent\textit{#1.}\enspace}
\numberwithin{equation}{section}
\begin{document}
\interdisplaylinepenalty=10000
\renewcommand\labelenumi{\textup{(\theenumi)}}

\begin{frontmatter}
\title{The multiplicative Merino--Welsh inequality for graphs of minimum degree at least three}
\author{Jungang Chen\corref{cor}}
\cortext[cor]{Corresponding author.}
\ead{jgchen@stu.xmu.edu.cn}
\affiliation{organization={School of Mathematical Sciences, Xiamen University},
  city={Xiamen},state={Fujian 361005},country={China}}

\begin{abstract}
We prove that in every finite loopless bridgeless multigraph of minimum
degree at least three, the product of the numbers of acyclic and
totally cyclic orientations strictly exceeds the square of the
number of maximal spanning forests. By planar duality, the same
strict inequality holds for every simple bridgeless planar graph
with at least one edge. More generally, for any connected loopless
bridgeless multigraph $G$ with at least one edge and $k$ vertices of
degree two, we prove that
$T_G(2,0)T_G(0,2)>(16/17)^kT_G(1,1)^2$; taking one-vertex unions of
copies of $G$ then establishes the multiplicative Merino--Welsh
conjecture whenever $k\le2$.

The proof reduces the problem to graphs obtained by doubling every
edge. From a minimal counterexample in this class we pass to a
weighted graph on $n$ vertices, and use local replacements to
distribute the inclusion probability of each edge in a random
spanning tree between its endpoints so that every vertex receives at
least one unit, contradicting the fact that these probabilities sum
to $n-1$.
\end{abstract}

\begin{keyword}
Merino--Welsh conjecture \sep Tutte polynomial \sep spanning tree \sep
orientation \sep multigraph
\MSC[2020] 05C31 \sep 05C05 \sep 05C20
\end{keyword}
\end{frontmatter}

\section{Introduction}

For a graph $G$, let $A(G)$ and $C(G)$ count its acyclic and totally
cyclic orientations, respectively, and let $\tau(G)$ count its maximal
spanning forests. These counts are given by
\[
 A(G)=T_G(2,0),\qquad C(G)=T_G(0,2),\qquad \tau(G)=T_G(1,1).
\]
Throughout, graphs are finite with at least one vertex; parallel
edges are allowed and count with multiplicity towards the degree
$d(v)$ of a vertex $v$. We follow Bondy and Murty~\cite{BM} for
standard graph terminology.
An orientation is totally cyclic if every edge lies on a directed
cycle. In a connected graph the totally cyclic orientations are precisely
the strongly connected orientations (briefly, \emph{strong orientations}), and
$\tau(G)$ is the number of spanning trees. We write
\[
             \rho(G)=\frac{A(G)C(G)}{\tau(G)^2}.
\]
The Merino--Welsh conjecture~\cite{MW} asks whether
$\max\{A(G),C(G)\}\ge\tau(G)$ for every connected loopless
bridgeless graph. Conde and Merino~\cite[Conjecture~2.2]{CM}
proposed the stronger product inequality $\rho(G)\ge1$ for
loopless 2-connected graphs. This formulation extends to all
loopless bridgeless graphs by multiplicativity over blocks and
components. Indeed, a block consisting of $h\ge2$ parallel edges
has counts $2,2^h-2,h$, and $2(2^h-2)\ge h^2$. An isolated vertex
contributes a factor of one. The analogous product inequality for
matroids fails even for parallel doublings of uniform
matroids~\cite{BCCP}.

Our main result establishes the strict inequality under a minimum
degree condition.

\begin{theorem}\label{main}
Every loopless bridgeless graph $G$ with $\delta(G)\ge3$ satisfies
\[
                 T_G(2,0)\,T_G(0,2)>T_G(1,1)^2 .
\]
\end{theorem}

In particular, the theorem applies to all loopless bridgeless regular
graphs of degree at least three. It also has a consequence for graphs
with arbitrarily many vertices of degree two.

\begin{corollary}\label{plane}
Every simple bridgeless planar graph $G$ with at least one edge
satisfies $\rho(G)>1$.
\end{corollary}
\begin{proof}
By multiplicativity it suffices to consider each component $H$ with
at least one edge. Fix a plane embedding of $H$. Since $H$ is
loopless and bridgeless, so is its dual $H^*$. Moreover, a facial
walk in $H$ cannot have length one (which would require a loop) or
length two (which would require parallel edges or a bridge traversed
twice), so $\delta(H^*)\ge3$. Applying Theorem~\ref{main} to $H^*$
together with $T_{H^*}(x,y)=T_H(y,x)$ yields $\rho(H)=\rho(H^*)>1$.
\end{proof}

\subcase{Related results}
Noble and Royle~\cite{NR} established the product inequality for
series-parallel graphs. Ok~\cite[Theorem~5.1.3]{Ok} proved it
for graphs of pathwidth at most three. Xu, Dong and Xu~\cite{XDX}
proved it for connected bridgeless chordal graphs. Chen and
Xie~\cite{CX} obtained quantitative bounds for joins, including
strict inequality for joins of at least three nonempty graphs.

For a connected loopless bridgeless graph with $n$ vertices and $m$
edges, V\'ali~\cite[Theorem~3]{Vali} proved the product inequality
when $m\le1.21(n-1)$ or $m\ge5.62(n-1)$. His one-sided bounds give
$A(G)\ge\tau(G)$ when $m\le1.64(n-1)$ and $C(G)\ge\tau(G)$ when
$m\ge2.55(n-1)$. Thomassen~\cite[Theorem~5]{Thomassen} studied the
first one-sided inequality under an upper bound of three on the
degrees. As Hansen~\cite[Section~2.3]{Hansen} observed, three
parallel edges on two vertices give an exception. Here $A=2<3=\tau$,
yet $C=6$ and $\rho=4/3$.

To see that Theorem~\ref{main} covers new ground, consider any
connected simple $4$-regular bipartite graph on $n\ge10$ vertices.
Every cut has even size, so the graph is bridgeless and
Theorem~\ref{main} applies, yet its density $m/(n-1)=2n/(n-1)$
lies strictly between $1.64$ and $2.55$. A shortest cycle is induced
and has length at least four, ruling out chordality; any nontrivial
join on $n$ vertices has a vertex of degree at least $n/2>4$; and
minimum degree four rules out $3$-degeneracy, hence treewidth at
most three (and in particular series-parallel graphs and graphs of
pathwidth at most three).

\subcase{The role of vertices of degree two}
Deleting an edge incident with a cubic vertex reduces its degree to
two. We keep track of this change by writing
$n_2(G)=|\{v\in V(G):d(v)=2\}|$.

\begin{theorem}\label{strong}
Let $G$ be a connected loopless bridgeless graph with at least one edge. Then
\begin{equation}\label{target}
                  \rho(G)>\beta^{n_2(G)},\qquad \beta=16/17 .
\end{equation}
\end{theorem}

When $n_2(G)=0$, Theorem~\ref{strong} gives Theorem~\ref{main}
by multiplication over components. For $n_2(G)\ge2$ we can
recover two powers of $\beta$ by joining copies of $G$ at vertices
of degree two.

\begin{corollary}\label{chaincor}
Let $G$ be connected, loopless and bridgeless, with at least one
edge. Write $k=n_2(G)$. If $k=1$, then $\rho(G)>1$. If $k\ge2$,
then $\rho(G)\ge\beta^{k-2}$. In particular, the product conjecture
holds whenever $k\le2$.
\end{corollary}
\begin{proof}
If $k=1$, identify the degree-two vertices of two disjoint copies
of $G$. The resulting graph has minimum degree at least three and
ratio $\rho(G)^2$, so Theorem~\ref{main} applies.

If $k\ge2$, choose distinct degree-two vertices $u,v$. Take $t$
disjoint copies of $G$ and identify $v$ in copy $i$ with $u$ in
copy $i+1$ for $1\le i<t$. Each identification is a one-vertex
union and replaces two degree-two vertices by one vertex of degree
four. The resulting graph is loopless and bridgeless. Its ratio
is $\rho(G)^t$ and it has $t(k-2)+2$ vertices of degree two.
By Theorem~\ref{strong},
\[
              \rho(G)^t>\beta^{t(k-2)+2}.
\]
Raise both sides to the power $1/t$ and let $t$ tend to infinity.
\end{proof}

The weak inequality at $k=2$ is best possible. Doubling every edge
of a nontrivial path gives $k=2$ and $\rho=1$. It also follows by
duality that a connected loopless bridgeless planar counterexample
would have at least three vertices of degree two and at least three
faces of length two in every plane embedding.

\subcase{Reduction to parallel classes}
Call an edge \emph{single} if it has no parallel mate, and let
$s(G)$ be the number of single edges in $G$. The
\emph{simplification} of a loopless graph retains one edge from
each parallel class, and a \emph{doubled tree} is obtained from a
tree (possibly a single vertex) by doubling every edge.

\begin{proposition}\label{gap}
Let $H$ be connected and loopless with $s(H)=0$.
A doubled tree has $\rho(H)=1$. Every other such graph has
$\rho(H)\ge4/3$. If the simplification of $H$ contains a cycle,
then $\rho(H)\ge7/4$.
\end{proposition}

A bundle of three edges attains $4/3$. The larger bound for a
cyclic simplification will control a shore of a two-edge cut when
the cut edges share an endpoint on the other shore.

\subcase{Outline of the proof}
The proof splits into two independent minimal-counterexample
arguments. In Sections~\ref{net} and~\ref{ind}, we assume
Proposition~\ref{gap} and deduce Theorem~\ref{strong} by
minimising $(s(G),|E(G)|)$ lexicographically. Deletion--contraction
bounds the product of contributions across a series class, ruling
out series classes of size at least three; we then eliminate
vertices of degree two and analyse single edges outside two-edge
cuts, forcing a two-edge cut of single edges with a shore having no
single edges, to which Proposition~\ref{gap} applies.

Sections~\ref{doubled}--\ref{quartic} prove Proposition~\ref{gap}
by reducing to doubled graphs and minimising $(|E(X)|,\rho(X))$
lexicographically, which allows comparisons with graphs of the same
size. Compressing a minimal counterexample yields a simple graph $L$
with edge conductances one or two. Writing $p_e$ for the probability
that a random spanning tree of $L$ contains $e$, we have
\[
                       \sum_{e\in E(L)}p_e=|V(L)|-1 ,
\]
and we reach a contradiction by splitting each $p_e$ between its
endpoints so that every vertex of $L$ receives at least one unit.

While edge-by-edge bounds suffice at vertices of degree at least
six, smaller degrees require the four local estimates collected in
Lemma~\ref{local}. To establish them, we compare several
replacements of a small subgraph on a fixed exterior. Whereas
Ok~\cite[Theorem~5.3.2]{Ok} gives a terminal-partition criterion
for a single replacement, we combine several replacements via a
weighted Cauchy--Schwarz inequality, while the common exterior ties
their tree counts together through a single response matrix. In the
four-terminal configurations, averaging over terminal swaps leaves
only principal minors in the determinant expansion, whose signs in
the weighted sum permit an application of Hadamard's inequality.
Section~\ref{tools} sets up this comparison framework;
Section~\ref{three} handles vertices of degree three and five in
$L$ using three terminals; and Sections~\ref{centres}
and~\ref{quartic} handle adjacent cubic vertices and vertices of
degree four using four terminals.

From now on, graphs are connected unless otherwise stated.

\section{Counting orientations and spanning trees across cuts}\label{net}

Suppose two edges separate a connected subgraph from the rest of
the graph. In a strong orientation, a directed path between its
attachment points may leave the subgraph. We encode the possible
return path by identifying the two attachment points.
Lemma~\ref{cycle} then turns a series class into a product of
two-terminal contributions.

We retain loops under contraction and identification. Each loop
has two orientation labels and forces $A$ to vanish. We use
deletion--contraction for the Tutte polynomial and the standard
network identities of Lyons and Peres~\cite[Chapters 2 and 4]{LP}.
The \emph{tree probability} of an edge is its inclusion probability
in a uniform spanning tree. In a network with conductances, a tree
is sampled with probability proportional to the product of the
conductances of its edges.

Let $H$ have distinct terminals $x,y$, and put $H'=H/(x=y)$.
Write $A,C,\tau$ for the counts on $H$ and use primes for those on
$H'$. An acyclic orientation of $H'$ lifts to one of $H$, and a
strong orientation of $H$ projects to one of $H'$. Both maps
preserve the orientation labels on the edges, so $A'\le A$ and
$C'\ge C$. For coincident terminals set $C'=C$. In either case put
\[
                   g(H)=\frac{A(C+C')}{\tau^2}.
\]
For $x\ne y$, deletion--contraction shows that $C+C'$ counts
strong orientations after adding an edge between $x$ and $y$.
In Lemma~\ref{cycle} this edge will stand for a return path outside $H$.

For distinct terminals write $H+\PP$ and $H+S$ for the graphs
obtained by joining them with a digon (two parallel edges) and
with a path of length two through a new vertex, respectively.

\begin{lemma}\label{merge}
Let $H$ be a connected loopless graph with distinct terminals $x,y$.
\begin{enumerate}
\item If $d_H(x)\le h$, then $C\le(1-2^{1-h})C'$.
\item If $x,y$ are nonadjacent vertices of degree at most two and
$H-\{x,y\}$ is connected, then $3C\le C'$.
\item Suppose that $H$ is obtained by doubling every edge of a graph,
that $x,y$ are nonadjacent and that $d_H(x)=4$.
Then $C'/C\ge127/98$ if $d_H(y)=4$ and $C'/C\ge23/20$
if $d_H(y)=8$.
\end{enumerate}
\end{lemma}
\begin{proof}
We use deletion--contraction simultaneously before and after
identifying $x,y$. In a branch with a bridge before identification
we have $C=0$, so the desired inequality holds. A loop contributes
a factor of two to both counts. An ordinary edge not incident with
$x$ still has distinct ends after identification, and a cycle
through it projects to a closed trail. It therefore remains
ordinary. Both deletion and contraction of this edge commute with
the identification.

For part~(1), expand along all edges not incident with $x$. Since
deleting non-bridges preserves connectivity, each surviving branch
is a star of bundles centred at $x$ in which $x$ and $y$ are joined
by a bundle of size $j$ with $1\le j\le h$. If $j=1$ then $C=0$
and the bound is trivial; for $j\ge2$ the bundle factor changes
from $2^j-2$ to $2^j$ while all other factors are unchanged, giving
the ratio $1-2^{1-j}\le1-2^{1-h}$.

For the second assertion, a terminal of degree one gives a bridge
and hence $C=0$. We may therefore assume that both terminals have
degree two.
Apply deletion--contraction only to edges on cycles of $H-\{x,y\}$,
so that this graph remains connected. Remove loops and cancel their
common factors. Once a tree remains, detach the four terminal
incidences as separate leaves, two labelled $x$ and two labelled
$y$. To recover $H$ we identify leaves with the same label, and
to recover $H'$ we identify all four. An unmarked leaf gives $C=0$.
Suppressing unmarked vertices of degree two preserves both counts,
since their incident edges must be oriented coherently. The resulting
tree has either one internal vertex of degree four or two adjacent
internal vertices of degree three. The first case gives $(C,C')=(4,14)$.
With two internal vertices, the edge joining them is a bridge
unless each meets both terminals. If each meets both, there are
three paths between the internal vertices. Each path must be
oriented consistently, and only the two choices directing all
three paths alike fail to give a strong orientation.
Identifying the terminals gives a triangle with two doubled sides.
For either direction of the single edge, each doubled side admits
three choices that allow a directed return path. This gives $(6,18)$.

For the last assertion, expand along edges incident with neither
terminal and cancel common loop factors. We work with the equivalent
inequalities $127C\le98C'$ and $23C\le20C'$, respectively. A branch
with $C=0$ satisfies either inequality. In any remaining branch,
each nonterminal vertex is joined by bundles to one or both
terminals. Vertices adjacent to
only one terminal contribute common factors. For each vertex
adjacent to both, write the two multiplicities as $2p_i,2q_i$.
They are even because no edge incident with a terminal was used in
the expansion. Thus $p_i,q_i\ge1$,
$\sum p_i\le2$ and $\sum q_i\le d_H(y)/2$. Among the orientations
of these two bundles that are strong after identification, the
fraction already strong before identification is
\[
 t_i=\frac{(4^{p_i}-2)(4^{q_i}-2)}{4^{p_i+q_i}-2}.
\]
Each of the other orientations admits a directed path between the
terminals in just one direction, with both directions equally frequent.
The whole graph fails to be strong precisely when every vertex
adjacent to both terminals allows passage in only one direction
and that direction is the same for all of them. Hence on this branch
\[
                  C/C'=1-2\prod_i((1-t_i)/2).
\]
With one index the worst cases are $(p_1,q_1)=(2,2),(2,4)$,
since $t_1$ increases in both arguments. Substitution gives
$C/C'=98/127$ and $C/C'=1778/2047<20/23$, respectively. With two
indices, $p_1=p_2=1$ and
\[
 \frac{1-t_i}{2}=\frac{4^{q_i}+1}{4^{q_i+1}-2}>\frac14 .
\]
For $d_H(y)=4$ both factors equal $5/14$. For $d_H(y)=8$
one of the $q_i$ is at most two, so the corresponding factor
is at least $17/62$. These give the required bounds in both
cases. Summing over branches completes the proof.
\end{proof}

The next lemma bounds the contribution of a shore with no single
edges. It is the only result in this section that assumes
Proposition~\ref{gap}.

\begin{lemma}\label{leaf}
Assume Proposition~\ref{gap}. If $H$ is loopless, $s(H)=0$ and
its terminals are distinct, then $g(H)\ge3$. For nonadjacent
terminals we have $g(H)\ge7/2$.
\end{lemma}
\begin{proof}
If the simplification contains a cycle, then
$g(H)\ge2\rho(H)\ge7/2$. Otherwise let the path between the terminals
in the simplified tree use bundles of sizes $h_1,\ldots,h_\ell$.
After identification the bundles on this path form a cycle.
For a strong orientation they must admit a common direction
around it. Counting the two directions and subtracting their
intersection gives
\[
  1+\frac{C'}C=2\prod_{i=1}^\ell\frac{2^{h_i}-1}{2^{h_i}-2}.
\]
This also holds for $\ell=1$, when the bundle becomes loops.
A bundle of size $h$ has ratio $2(2^h-2)/h^2\ge1$.
Keeping just the path factors in $g(H)=\rho(H)(1+C'/C)$ gives
\[
       g(H)\ge2\prod_{i=1}^{\ell}\frac{2(2^{h_i}-1)}{h_i^2}
              \ge 2(3/2)^\ell .
\]
For the last inequality, $2(2^h-1)/h^2$ equals $3/2$ at $h=2$
and $14/9$ at $h=3$, and increases for $h\ge3$ since
$2h^2>(h+1)^2$. Hence $g(H)\ge3$ when $\ell\ge1$, and
$g(H)\ge9/2>7/2$ when the terminals are nonadjacent (so
$\ell\ge2$).
\end{proof}

In a loopless bridgeless graph, a \emph{series class} is a maximal
set of edges that belong to precisely the same cycles. Two distinct
edges are in the same class if and only if deleting both disconnects
the graph. We call such a pair a \emph{two-edge cut} and the two
components left by deletion its \emph{shores}.

\begin{figure}[htbp]
\centering
\begin{tikzpicture}[mwgraph]
  \foreach \i/\x in {1/-4.2,2/-1.4,3/1.4,4/4.2}{
    \draw[mwregion] (\x,0) ellipse (.75 and .45);
    \node at (\x,0) {$H_{\i}$};
    \coordinate (a\i) at (\x-.75,0);
    \coordinate (b\i) at (\x+.75,0);
  }
  \foreach \i/\j in {1/2,2/3,3/4}{
    \draw[mwcut] (b\i)--node[above] {$e_{\i}$} (a\j);
  }
  \draw[mwcut,rounded corners=7pt] (a1)--(-5.38,0)--(-5.38,1.02)
    --node[above] {$e_4$} (5.38,1.02)--(5.38,0)--(b4);
  \foreach \i in {1,...,4}{
    \node[mwpoint] at (a\i) {}; \node[mwpoint] at (b\i) {};
  }
\end{tikzpicture}
\caption{Deleting a series class leaves bridgeless components $H_i$.
The two marked terminals of a component may coincide.}%
\label{fig:series}
\end{figure}
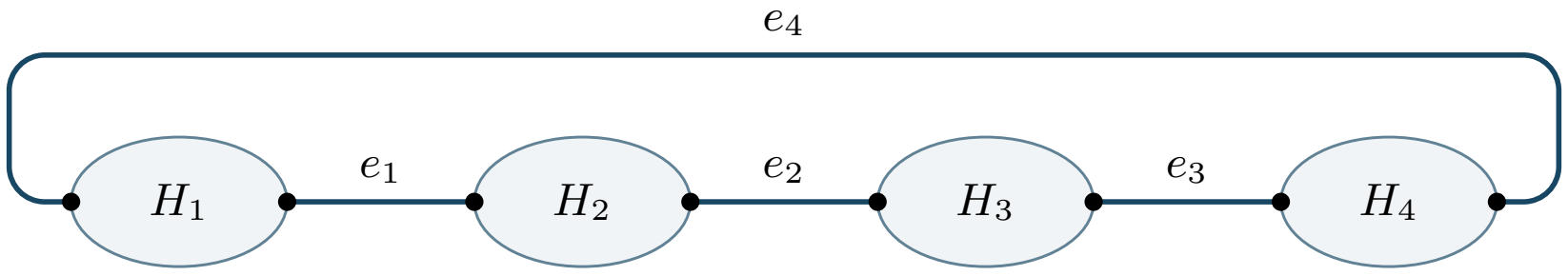

Deleting a series class of size $k\ge2$ leaves $k$ bridgeless
components $H_1,\ldots,H_k$ joined cyclically by the class edges.
To see this, contract each component to a vertex. Every cycle of
the quotient lifts to a cycle by joining successive attachment
points within their components. The lifted cycle contains the
entire class, so the contracted graph is a cycle. A bridge inside a component would
have to separate its two attachment points, or it would also be a
bridge of the original graph. It would then lie on exactly the cycles
that use the class, contrary to maximality. We take the attachment
points as terminals and allow them to coincide.
Figure~\ref{fig:series} illustrates the decomposition for $k=4$.

\begin{lemma}\label{cycle}
Let $G$ be loopless and bridgeless, and let $e$ belong to a
series class of size $k\ge2$ in $G$. Then
\begin{equation}\label{chain}
          \prod_{i=1}^k g(H_i)
          =\frac{A(G-e)C(G)}{\tau(G-e)^2}.
\end{equation}
\end{lemma}
\begin{proof}
Write $A_i,C_i,\tau_i$ for the counts on $H_i$ and $C_i'$ for
its strong count after the terminal identification. The other $k-1$
class edges are bridges in $G-e$, so
\[
 \tau(G-e)=\prod_i\tau_i,\qquad A(G-e)=2^{k-1}\prod_i A_i .
\]
In a strong orientation the class edges are oriented coherently.
Fix either cyclic direction. Within each component the orientation
must become strong on adding a return edge from the exit terminal
to the entry terminal. Conversely, this condition supplies a directed
path from entry to exit in every component with distinct terminals.
The other components can therefore replace each return edge by a
directed path. By deletion--contraction and reversal there are
$(C_i+C_i')/2$ choices in each component, also for
coincident terminals by convention. Hence
$C(G)=2^{1-k}\prod_i(C_i+C_i')$, proving~\eqref{chain}.
\end{proof}

\section{Reducing the inequality to graphs without single edges}\label{ind}

The proof uses two applications of deletion--contraction. The first
bounds the product in Lemma~\ref{cycle} and excludes long series
classes. The second examines single edges outside two-edge cuts.
Together they force a cut with a shore to which
Proposition~\ref{gap} applies.

For the usual product conjecture, Noble and Royle~\cite[Section~2]{NR}
showed that in a counterexample with the fewest edges every edge
would lie in a series or parallel class of size two or three.
Chen, Jin and Ma~\cite[Theorem~5.9(ii)]{CJM} proved that in a
smallest counterexample among all loopless coloopless matroids
the ground set splits into series and parallel classes of size two.
Here deletion can change the exponent in~\eqref{target}, so the
cut properties needed for the induction require a separate argument.

\begin{proof}[Proof of Theorem~\ref{strong} assuming Proposition~\ref{gap}.]
Choose a counterexample $G$ minimising $(s(G),|E|)$
lexicographically. Write $N=n_2(G)$. If $s(G)=0$,
Proposition~\ref{gap} gives $\rho(G)>1$ unless $G$ is a doubled tree.
Every nontrivial doubled tree has $N\ge2$ and hence
$\rho(G)=1>\beta^N$. Thus $s(G)>0$.

Let $e$ be single. Contracting $e$ creates no loop, preserves
bridgelessness and leaves at least one edge. Every parallel class
of size at least two remains in a parallel class of at least that
size, so $s(G/e)<s(G)$. The new vertex has degree equal to the sum
of the end degrees minus two. It can have degree two only if both
ends had degree two. Hence $n_2(G/e)\le N$. Finally, an acyclic
orientation of $G/e$ lifts to one of $G-e$ in which the ends of $e$
are incomparable. Either direction of $e$ is then possible, giving
$A(G)\ge2A(G/e)$.

\subcase{A product bound for series classes}
Suppose a single edge $e$ belongs to a series class of size $k\ge2$.
Since $G-e$ has a bridge, $C(G/e)=C(G)$. The counterexample
inequality for $G$ and minimality applied to $G/e$ give
\[
 \beta^{N/2}\tau(G)\ge\sqrt{A(G)C(G)},\qquad
 \beta^{N/2}\tau(G/e)<\sqrt{A(G/e)C(G)} .
\]
Subtracting and using $\tau(G)-\tau(G/e)=\tau(G-e)$ gives
\[
 \beta^{N/2}\tau(G-e)>
       \sqrt{C(G)}\bigl(\sqrt{A(G)}-\sqrt{A(G/e)}\bigr).
\]
Set $a_e=A(G/e)/A(G)\le1/2$. Since $A(G-e)=(1-a_e)A(G)$,
Lemma~\ref{cycle} gives
\begin{equation}\label{product}
 \prod_i g(H_i)<\beta^N\frac{1+\sqrt{a_e}}{1-\sqrt{a_e}}
                   \le(3+2\sqrt2)\beta^N<6\beta^N .
\end{equation}

All edges in this class are single, since a parallel mate of
another class edge would give a digon avoiding $e$.
Let $N_i$ count the degree-two vertices of $G$ in $H_i$, so $\sum_i N_i=N$.
Deleting the class preserves every parallel bundle, so
$s(H_i)<s(G)$. If $H_i$ has an edge, minimality gives
$\rho(H_i)>\beta^{n_2(H_i)}$. A one-vertex component has ratio
one, coincident terminals, $N_i=1$ and $g(H_i)=2$. We claim that
\begin{equation}\label{gi}
   g(H_i)\ge
   \begin{cases}
     2\beta^{N_i}   &\text{for distinct terminals},\\
     2\beta^{N_i+1} &\text{for coincident terminals}.
   \end{cases}
\end{equation}
Indeed $g(H_i)\ge2\rho(H_i)$, and a common terminal accounts for
at most one new vertex of degree two. For distinct terminals, if
any new vertex of degree two appears, Lemma~\ref{merge}(1) gives
$C_i'\ge2C_i$, so $g(H_i)\ge3\beta^{N_i+2}>2\beta^{N_i}$.

If $k\ge3$, the product is at least $(2\beta)^k\beta^N>6\beta^N$,
contrary to~\eqref{product}. Every series class of size at least
three consists of single edges, since parallel edges form a digon.
Thus all series classes have size at most two.

\subcase{Vertices of degree two}
Suppose $N>0$ and choose a vertex $v$ of degree two. If its incident
edges form a digon, delete $v$ and both incident edges. Since this
digon is a block attached at a cut vertex and $s(G)>0$, the
remaining graph is still connected, loopless and bridgeless, has at
least one edge, and has the same ratio $\rho$. The deleted vertex
had degree two and only its neighbour can acquire degree two, so the
remaining graph has at most $N$ such vertices. It has the same number
of single edges as $G$ and fewer edges, contradicting minimality.

Otherwise, the incident edges form a series class of size two.
Let $x,y$ be the neighbours of $v$ and write $G=H+S$, where
$S$ is the path $xvy$. By maximality of the series class, $H$
is bridgeless. Let $j$ count the terminals of
degree two in $H$. Neither terminal had degree two in $G$, since
this would give a longer series class. Thus
$n_2(H)=N-1+j$ and $n_2(H+\PP)=N-1$.
Put $D=H+\PP$ as in Figure~\ref{fig:path}. Both $H$ and $D$ have
fewer single edges than $G$.

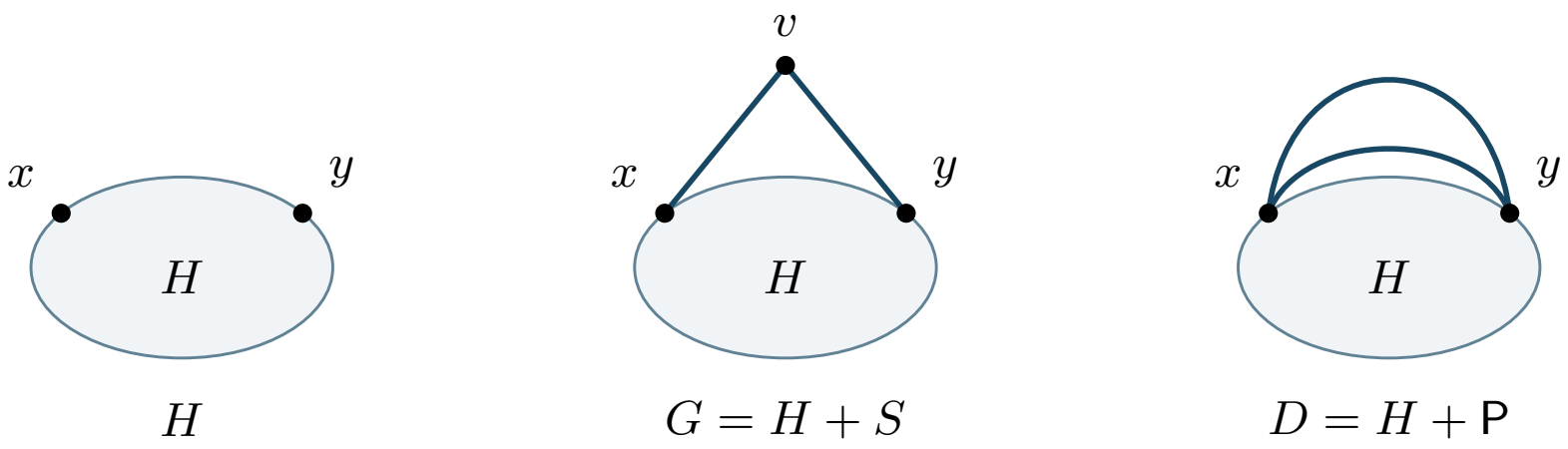
\begin{figure}[htbp]
\centering
\begin{tikzpicture}[mwgraph]
  \foreach \i/\name in {0/{$H$},1/{$G=H+S$},2/{$D=H+\PP$}}{
    \begin{scope}[xshift=\i*4cm]
      \draw[mwregion] (0,-.36) ellipse (1 and .60);
      \node at (0,-.42) {$H$};
      \coordinate (x) at (-.8,0); \coordinate (y) at (.8,0);
      \ifnum\i=1
        \draw[mwcut] (x)--(0,.98)--(y);
        \node[mwpoint,label=above:$v$] at (0,.98) {};
      \fi
      \ifnum\i=2
        \draw[mwcut] (x) .. controls (-.58,.57) and (.58,.57) .. (y);
        \draw[mwcut] (x) .. controls (-.65,1.18) and (.65,1.18) .. (y);
      \fi
      \node[mwpoint,label=above left:$x$] at (x) {};
      \node[mwpoint,label=above right:$y$] at (y) {};
      \node at (0,-1.37) {\name};
    \end{scope}
  }
\end{tikzpicture}
\caption{The common graph $H$, the path through $v$, and the digon
that replaces it. The edges of $H$ are unchanged.}%
\label{fig:path}
\end{figure}

Use unprimed counts for $H$. Deletion--contraction gives
\[
\begin{array}{c|ccc}
  & A & C & \tau\\ \hline
 G=H+S   & 3A+A' & C+C'  & 2\tau+\tau'\\
 D=H+\PP & A+A'  & C+3C' & \tau+2\tau'
\end{array}
\]
The combinations we need are
\[
  2\tau(G)=3\tau+\tau(D),\quad A(G)=2A+A(D),\quad
  C(D)=C+3C'=3C(G)-2C .
\]
Applying minimality to $H$ and $D$ in the first identity, followed
by Cauchy--Schwarz with first vector $(\sqrt{2A},\sqrt{A(D)})$, gives
\begin{align*}
 4\beta^{N-1}\tau(G)^2
 &<\left(3\sqrt{AC/\beta^j}+\sqrt{A(D)C(D)}\right)^2\\
 &\le A(G)\left[3C(G)+\left(\frac{9}{2\beta^j}-2\right)C\right].
\end{align*}
The case $j=0$ explains the choice of $\beta$. Since $C\le C(G)/2$,
the bracket is at most
\[
 \left(3+\tfrac12(\tfrac92-2)\right)C(G)
 =\tfrac{17}4 C(G)=\tfrac4\beta C(G).
\]
For $j>0$, Lemma~\ref{merge}(1) at a degree-two terminal gives
$C\le C(G)/3$. Since $9/(2\beta^j)-2\le9/(2\beta^2)-2<15/4$,
the same bound holds. In either case we obtain~\eqref{target},
a contradiction. Hence $\delta(G)\ge3$.

\subcase{Single edges outside two-edge cuts}
Let $e=xy$ be a single edge in no two-edge cut and put $H=G-e$.
Both $H$ and $H'=G/e$ are loopless and bridgeless. Since $e$ is
single, $x,y$ are nonadjacent in $H$. Let $j$ count the cubic ends
of $e$. We have $n_2(H)=j$, $n_2(H')=0$ and
\[
   q=\frac{C(G/e)}{C(G)}=\frac{C'}{C+C'},\qquad
   a_e=\frac{A(G/e)}{A(G)}\le\frac12 .
\]
Applying minimality to both terms in $\tau(G)=\tau(H)+\tau(H')$
gives
\[
 1\le\rho(G)^{-1/2}<
    \sqrt{(1-a_e)(1-q)/\beta^j}+\sqrt{a_e q}.
\]
For $j=0$ the right-hand side is at most one by Cauchy--Schwarz.
For $j=1$, Lemma~\ref{merge}(1) applied to $H$ gives $q\ge2/3$.
For $j=2$, if $H-\{x,y\}=G-\{x,y\}$ is connected, part~(2)
of the lemma gives $q\ge3/4$.
In both cases $1-q\le1/(j+2)$. By weighted Cauchy--Schwarz the
square of the right-hand side is at most
\[
 \left(1-a_e+\frac43a_e\right)
 \left(\frac{1-q}{\beta^j}+\frac34 q\right)
 \le\frac76\left(\frac34+\frac{\beta^{-j}-3/4}{j+2}\right)
 \le\frac76\left(\frac34+\frac5{48}\right)<1,
\]
where the last bound uses $\beta^{-1}=17/16$ and $\beta^{-2}<7/6$.

Thus every single edge outside the two-edge cuts has two cubic
ends whose removal disconnects $G$. Every component of $G-\{x,y\}$
needs at least two edges to $\{x,y\}$, since $G$ has no bridge.
There are just four such edges in total, so there are exactly two
components. If one component met only $x$, it would use both
remaining edges at $x$, making $xy$ a bridge. The same holds for $y$.
Each component is therefore separated from the rest of $G$ by two
single edges, one at each end. Since $s(G)>0$, a two-edge cut of
single edges exists in all cases.

\subcase{A smallest shore}
Choose a shore $H_1$ of minimum order among all shores of two-edge
cuts of single edges. Let $H_2$ be the opposite shore.
Both are bridgeless, since the cut pair is a maximal series class.

We claim that $s(H_1)=0$. Suppose that $H_1$ contains a single edge $e$.
If $e$ belongs to a cut pair, its partner is single, since a
parallel mate would give a digon avoiding $e$. The partner must
also lie in $H_1$. Indeed, if it were an edge of the chosen cut, the
series class would have size at least three. If it lay in $H_2$, deleting
the pair would leave both bridgeless shores connected and both cut
edges intact. Thus the new cut lies entirely in $H_1$. The connected
graph $H_2$ lies on one side of this cut, leaving a strictly smaller
shore in $H_1$. If $e$ belongs to no cut pair, deleting
its ends leaves two components as above. The one disjoint from $H_2$
again gives a smaller shore. Both cases contradict minimality.

If the terminals of $H_1$ coincide, $H_1$ cannot be a doubled tree:
a single vertex would have degree two in $G$, and a nontrivial
doubled tree would have a leaf other than the common terminal, which
likewise would have degree two in $G$, contradicting
$\delta(G)\ge3$.
The terminals of $H_2$ are distinct since the cut edges are single.
Thus $G$ is the one-vertex union of $H_1$ and $H_2+S$. In $H_2+S$
the distinct terminals recover their degrees in $G$, so only the
new internal vertex has degree two. This graph has as many single
edges as $G$ and fewer edges in total. Proposition~\ref{gap} and
minimality give
$\rho(G)>(4/3)\beta>1$.

Hence $H_1$ has distinct terminals and $g(H_1)\ge3$ by
Lemma~\ref{leaf}. As $N=0$,~\eqref{product} gives $g(H_1)g(H_2)<6$.
By~\eqref{gi} the terminals of $H_2$ must coincide, and
$g(H_2)\ge2\beta$. Since $(7/2)(2\beta)>6$, Lemma~\ref{leaf}
forces the terminals of $H_1$ to be adjacent.

Contracting either cut edge $e$ now adds a parallel mate to an
edge of $H_1$ and attaches $H_2$ at one vertex. Thus
$A(G/e)=A(H_1)A(H_2)$, whereas $A(G-e)=2A(H_1)A(H_2)$, giving
$a_e=1/3$ by deletion--contraction. Substituting this into the
first bound in~\eqref{product} yields the contradiction
\[
       6\beta\le g(H_1)g(H_2)<2+\sqrt3<4 .
\]
\end{proof}

\section{The Merino--Welsh inequality for doubled graphs}\label{doubled}

We now set aside the induction on single edges. First we reduce
Proposition~\ref{gap} to the case in which every edge is doubled.
A minimal counterexample in this narrower class will give a weighted
graph whose spanning tree probabilities satisfy incompatible bounds.

\subsection{Reduction to the \texorpdfstring{$7/4$}{7/4} bound for doubled graphs}\label{reducepure}

Write $2K$ for the graph obtained by doubling every edge of $K$.
The bound we need is
\begin{equation}\label{pure}
                   \rho(2K)\ge7/4
       \qquad\text{if $K$ is connected, loopless and contains a cycle.}
\end{equation}
Here a digon counts as a cycle. We call $K$ the \emph{underlying graph}
of $2K$ and allow $K$ itself to have parallel edges.
The constant in~\eqref{pure} is sharp, attained when $K$ is a
digon so that $2K$ is a bundle of four edges with
$\rho(2K)=2(2^4-2)/4^2=7/4$.

\begin{proof}[Proof of Proposition~\ref{gap} assuming~\eqref{pure}.]
If the simplification is a tree, multiply the bundle ratios
$2(2^h-2)/h^2$. They are $1,4/3,7/4$ at $h=2,3,4$ and
increase thereafter. In particular, a bundle of size at least
four guarantees the bound $7/4$ in this case too.

Now suppose that the simplification contains a cycle. Induct on
the number of edges. If every class is a digon, use~\eqref{pure}.
Otherwise choose a class of size $k\ge3$ and remove it. If this
disconnects the graph, one component still has a cycle in its
simplification. Apply induction to that component. The other
component contributes at least one by induction or the tree case,
and the bundle also contributes at least one.

Let $H$ be the connected graph left in the remaining case and take
the ends of the removed class as terminals. Write $G$ for the
original graph and choose an edge $e$ of the class. Both $G-e$ and
$H'$ have ratio at least $7/4$. Indeed $G-e$ has the original
simplification. Take a path between the terminals in $H$.
The path has length at least two, since the entire class was
removed. In $H'$ it gives a cycle in the simplification if its length
is at least three, and a bundle of size at least four if its length
is two. Thus either induction or the tree case applies.

Now $\tau(G)=\tau(G-e)+\tau'$ and $A(G)=A(G-e)=A+A'\ge2A'$.
Since $C\le C'$,
\[
 C(G)=C+(2^k-1)C'\ge\max\{2C(G-e),7C'\}.
\]
Consequently
\[
 \sqrt{7/4}\,\tau(G)
 \le\sqrt{A(G-e)C(G-e)}+\sqrt{A'C'}
 \le\left(\frac1{\sqrt2}+\frac1{\sqrt{14}}\right)\sqrt{A(G)C(G)} .
\]
The factor in parentheses is less than one, as required.
\end{proof}

\subsection{A minimal counterexample to the \texorpdfstring{$7/4$}{7/4} bound}\label{eligible}

Suppose that~\eqref{pure} fails. Among the counterexamples $X=2K$
choose one minimising $(|E(X)|,\rho(X))$ lexicographically.
Put $\rho_0=\rho(X)$. We call $2J$ an \emph{eligible comparison}
if $J$ is connected and loopless, contains a cycle and satisfies
$|E(2J)|\le|E(X)|$. Our choice gives
\begin{equation}\label{eligiblebound}
             \rho(2J)\ge\rho_0
             \qquad\text{for every eligible comparison }2J .
\end{equation}
For fewer edges, this follows from~\eqref{pure} by minimality of
$|E(X)|$. For the same number of edges it follows from the choice
of $\rho_0$.

Breaking ties by $\rho$ will matter later when a local replacement
preserves the number of edges.

Recall that doubling a tree gives ratio one. We claim that $K$ is
a block. Otherwise, factoring at a cut vertex would
give factors equal to one for the doubled trees and at least $7/4$
for the remaining doubles by minimality. At least one factor would
be of the latter kind because $K$ contains a cycle.

A bundle of $h\ge4$ edges has ratio $2(2^h-2)/h^2\ge7/4$.
If $X$ has a parallel class of size $h\ge4$ and is not a bundle,
remove two edges from the class. Since $K$ is a block and has
more than two vertices, a path avoiding the class joins its ends.
The underlying graph therefore still contains a cycle. Restoring the two edges leaves $A$ unchanged and multiplies $C$ by
at least four, since $C_k=C+(2^k-1)C'$ with $C\le C'$ gives
$C_h-4C_{h-2}=3(C'-C)\ge0$. The tree count is affine in the size of the class,
since a tree uses at most one of its edges. Its constant term is
positive by the alternative path, so the count increases by a factor
strictly less than $h/(h-2)\le2$. This contradicts the choice of $X$.
Hence $K$ is simple.

If $K$ is a cycle of length $j\ge3$, the ratio is
\[
       \frac{(2^j-2)(2\cdot3^j-2^j)}{(j2^{j-1})^2}>7/4 .
\]
Indeed, for a strong orientation all digons must admit a common
direction around the cycle. For $j=3,4,5$ the ratios are $23/12$,
$511/256$ and $681/320$, respectively. For $j\ge5$ the ratio
increases by a factor of at least $(3/2)(j/(j+1))^2>1$ at each step.
Thus $|E(K)|-|V(K)|+1\ge2$.

\subsection{From doubled paths to weighted edges}\label{linkbounds}

A \emph{link} in $X$ is the double of a path of length one or two in $K$.
In the latter case its internal vertex must have degree two in $K$.
Write $\PP$ for a single digon and $\RR$ for two digons in series.
On removing a link, delete its internal vertex if present and
take its ends as terminals of the remaining doubled graph $H$.
The path lies on a cycle in $K$, and its internal vertex, if any,
has no other neighbour. Thus the underlying graph stays connected
and its cycle rank drops by one. In particular, $H$ is eligible.
If the terminals are nonadjacent, identifying them creates no
loop and preserves a cycle, so $H'$ is also eligible.
Reinserting the link gives the following counts.
\begin{equation}\label{links}
\begin{array}{c|ccc}
        &A&C&\tau\\ \hline
 \PP&A+A'&C+3C'&\tau+2\tau'\\
 \RR&3A+A'&5C+9C'&4\tau+4\tau'.
\end{array}
\end{equation}
The unprimed counts refer to $H$. The first row follows by
deletion--contraction. For the second, attach one digon at a new
vertex and then insert the second digon by the first row. Before
the second insertion the three counts are $2A,2C,2\tau$. Identifying
the new vertex with the other terminal gives $H+\PP$.

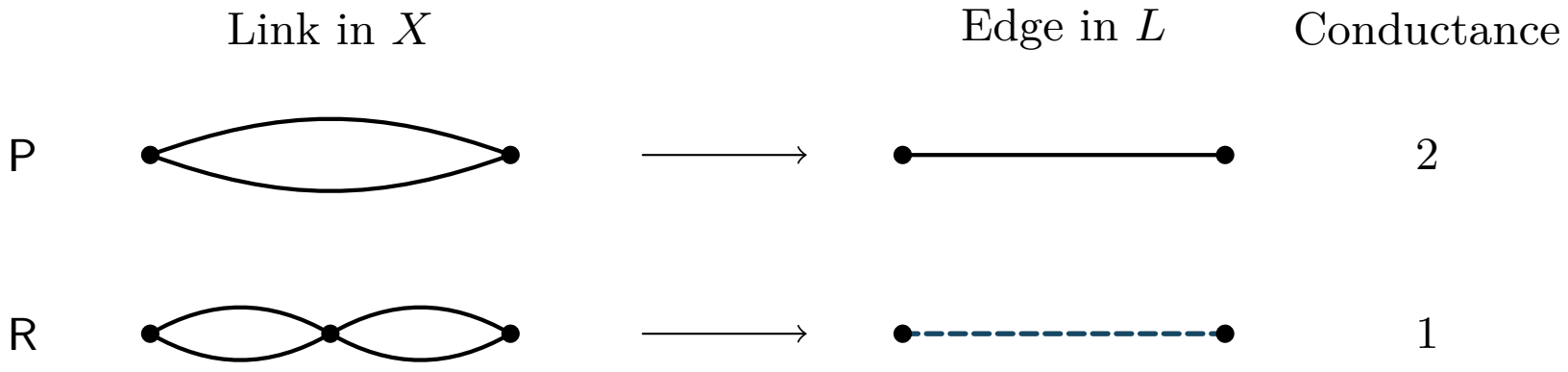
\begin{figure}[htbp]
\centering
\begin{tikzpicture}[mwgraph]
  \node at (-3,1.5) {Link in $X$};
  \node at (2.05,1.5) {Edge in $L$};
  \node at (4.55,1.5) {Conductance};
  \foreach \y/\kind/\style/\w in {0.63/\PP/mwP/2,-0.60/\RR/mwR/1}{
    \node at (-5.12,\y) {$\kind$};
    \draw[->,thin] (-.85,\y)--(.28,\y);
    \draw[\style] (.94,\y)--(3.16,\y);
    \node at (4.55,\y) {$\w$};
    \foreach \x in {.94,3.16}{\node[mwpoint] at (\x,\y) {};}
  }
  \draw[mwP] (-4.24,.63) to[bend left=20] (-1.76,.63)
                         to[bend left=20] (-4.24,.63);
  \foreach \x in {-4.24,-3}{
    \draw[mwP] (\x,-.6) to[bend left=30] (\x+1.24,-.6)
                        to[bend left=30] (\x,-.6);
  }
  \foreach \x in {-4.24,-1.76}{
    \node[mwpoint] at (\x,.63) {}; \node[mwpoint] at (\x,-.6) {};
  }
  \node[mwpoint] at (-3,-.6) {};
\end{tikzpicture}
\caption{Projection of the two types of link. The conductance is the
ratio of the joining multiplicity to the separating multiplicity.}%
\label{fig:links}
\end{figure}

Within a spanning tree of $X$, a link either joins its ends or
separates them. A $\PP$ link has one separating and two joining
configurations. An $\RR$ link has four of each. Dividing the joining
multiplicity by the separating multiplicity gives conductance two
for $\PP$ and one for $\RR$.
Write $p$ for the probability that the link connects its ends in
the spanning tree.
For example, a separating configuration on an $\RR$ link uses
exactly one of its two digons, with two choices of edge in that
digon. A joining configuration uses one edge of each digon.
Figure~\ref{fig:links} shows how these links will be represented
in the weighted graph $L$ constructed below.

\subcase{One digon}
For a link of type $\PP$, simplicity of $K$ makes the terminals
nonadjacent in $H$. Set $x=A/A'$ and $z=C'/C\ge1$.
Eligibility of $H$ and $H'$ gives $AC\ge\rho_0\tau^2$ and
$A'C'\ge\rho_0(\tau')^2$.
In the first row of~\eqref{links}, bound $A$ and $A'$ below by
$\rho_0\tau^2/C$ and $\rho_0(\tau')^2/C'$, respectively.
Dividing by $\rho(X)=\rho_0$ gives
\begin{equation}\label{one}
  1\ge(1+3z)\left((1-p)^2+\frac{p^2}{4z}\right),
      \qquad p=\frac{2\tau'}{\tau+2\tau'}.
\end{equation}
(For comparison, Davis~\cite{Davis} obtained $3/5<p<4/5$ for a
parallel pair in a minimum-edge counterexample to the product
conjecture.)

Since $(A-A')(3C'-C)\ge0$, we also have
$(A+A')(C+3C')\ge2AC+6A'C'$. Thus
\[
       1\ge2(1-p)^2+\tfrac32p^2,\qquad
       p\le(4+\sqrt2)/7<31/40 .
\]
For $0\le p\le5/8$ the right-hand side of~\eqref{one} increases
with $z\ge1$ and decreases with $p$. It equals one at $(p,z)=(3/5,1)$
and $1+17/14336$ at $(5/8,8/7)$. These estimates give the first
row of~\eqref{marg}. We prove the second row below.
\begin{equation}\label{marg}
\begin{array}{c|ccc|c}
 &z\ge1&z\ge8/7&z\ge127/98&\text{upper bound}\\ \hline
 p_{\PP}&\ge3/5&>5/8&>5/8&<31/40\\
 p_{\RR}&>7/16&>7/15&>1/2&<11/20
\end{array}
\end{equation}

Suppose that a path of length two joins the terminals in the
underlying graph of $H$. We claim $x\ge2$. Add a marker edge $f$
between the terminals, completing a triangle $\mathcal T$ in
$M=H+f$. We show $A(M)\ge3A(M/f)$ by simultaneous
deletion--contraction on edges outside $\mathcal T$.

A loop or a parallel mate of $f$ makes $A(M/f)=0$. Otherwise a
bridge outside $\mathcal T$ is a bridge on both sides and contributes
the same factor of two. An ordinary edge outside $\mathcal T$
remains ordinary after contracting $f$, since its ends remain
distinct and a cycle containing it projects to a closed trail.
Deletion and contraction therefore give matching terms on both sides.
Contracting an edge parallel to another edge of $\mathcal T$ creates
a loop, so every nonzero branch retains the triangle. The triangle
has six acyclic orientations and the digon obtained by contracting
$f$ has two. Since $A(M)=A+A'$ and $A(M/f)=A'$, this gives
$A+A'\ge3A'$ and hence $x\ge2$.

The two comparisons give
$\sqrt{\rho_0}(\tau+2\tau')\le\sqrt{AC}+2\sqrt{A'C'}$.
Substitution in~\eqref{links} yields
\[
      1\ge\frac{(x+1)(1+3z)}{(\sqrt{x}+2\sqrt z)^2}>1
                 \qquad(x\ge2,\ z\ge1).
\]
Indeed the fraction increases in both variables, as the partial
derivatives have the signs of $2\sqrt{xz}-1$ and $3\sqrt{xz}-2$.
This contradiction rules out triangles in $K$.

\subcase{Two digons in series}
We may replace $K$ by a graph with the same labelled cycle matroid
in which each series class forms a path. To construct it, retain
one edge of each class and contract the rest. The contracted edges
form a forest, since every cycle is a union of
whole classes. Each cycle projects to a nonempty closed trail.
Conversely, every cycle of the quotient lifts to a cycle by joining
consecutive attachments along paths in the contracted trees. If
one projected trail properly contained another, the corresponding
original cycles would be properly nested, since a retained edge
determines its whole class. Thus the projected trails are exactly
the cycles of the quotient. A loop would mean that an entire series
class was a cycle. In a block any two edges lie on a common cycle,
so this would force $K$ itself to be that cycle, which was already
excluded.

Subdivide each retained edge to restore the size of its class.
The resulting graph has exactly the original cycles. In particular
it is simple and triangle-free, and any two edges still lie on a
common cycle, so it is a block. Adding the same parallel copies
preserves the cycle matroid of $X$ and hence its Tutte polynomial.
In particular the number of edges and $\rho_0$ are unchanged.
Eligibility depends only on the edge bound and the class of the
comparison graph. We may therefore apply the one-digon estimates
to this representation, which we use from now on.

For two consecutive digons, the probability that the tree connects
the ends through both digons is $p=\tau'/(\tau+\tau')$.
In the separating case exactly one digon joins its ends, with the
two choices equally likely. Hence each digon joins its own ends
with probability $(1+p)/2<31/40$, giving $p<11/20$.
The terminals of $H$ are nonadjacent, since a third edge of $K$
joining them would complete a triangle. Define $x,z$ as above.
Both $H$ and $H+\PP$ are eligible, so
\[
  A\ge\frac{\rho_0\tau^2}{C},\qquad
  A+A'\ge\frac{\rho_0(\tau+2\tau')^2}{C+3C'} .
\]
Writing $3A+A'=2A+(A+A')$ in~\eqref{links} and substituting yields
\begin{equation}\label{two}
    1\ge\frac{5+9z}{16}
              \left(2(1-p)^2+\frac{(1+p)^2}{1+3z}\right).
\end{equation}
For $0\le p\le11/20$ and $z\ge1$, the right-hand side
of~\eqref{two} increases with $z$ and decreases with $p$.
At the three pairs
\[
 (7/16,1),\qquad(7/15,8/7),\qquad(1/2,127/98)
\]
its excesses over one are $47/8192$, $491/65100$ and $27/187768$,
respectively. This proves the second row of~\eqref{marg}. For
example, at $p=1/2$ the excess simplifies to
$9(6z^2-7z-1)/(64(3z+1))$.
At $(p,z)=(11/20,2)$ the excess is $677/8960$, so $z<2$.
A third consecutive digon in the same class would leave a terminal
of degree two in $H$, forcing $z\ge2$ by Lemma~\ref{merge}(1).
A path of length two between the terminals in the underlying graph
of $H$ would give $x\ge2$ by the marker argument. Comparing
$H$ and $H'$ with $X$ would then give
\[
            1\ge\frac{(3x+1)(5+9z)}
                    {16(\sqrt x+\sqrt z)^2}>1 .
\]
The two partial derivatives now have the signs of $3\sqrt{xz}-1$
and $9\sqrt{xz}-5$, respectively.

\subcase{The weighted graph}
In $K$, suppress the internal vertex of each series pair. Label
the resulting edges $\RR$ and the other edges $\PP$, and call the
labelled graph $L$. Its cycles are precisely the projected cycles
described above. Hence any two edges share a cycle, and no two
belong to exactly the same cycles. Thus $L$ is a block without a
two-edge cut. It is also simple. Two parallel
$\PP$ links would contradict simplicity of $K$, a parallel $\PP,\RR$
pair would give a triangle, and two parallel $\RR$ links would give
the alternative path just excluded. In particular, $\delta(L)\ge3$.

If a link has a cubic end in $L$, that end has degree four in the
doubled graph left after removing the link. Since $L$ is simple,
the terminals in this graph are nonadjacent. Lemma~\ref{merge}
gives $z\ge8/7$ for one cubic end and $z\ge127/98$ for two.

A spanning tree of $X$ projects to a spanning tree of $L$ by
keeping precisely the links that join their ends. Conversely, to
lift a tree $T$ of $L$, choose joining configurations on $T$ and
separating configurations elsewhere. If $E_{\PP}$ and $E_{\RR}$
are the two sets of links, the number of lifts is
\[
           4^{|E_{\RR}|}\,2^{|T\cap E_{\PP}|}
           =4^{|E_{\RR}|}\prod_{e\in T}w_e ,
 \qquad w_e=\begin{cases}2&e\in E_{\PP},\\1&e\in E_{\RR}.\end{cases}
\]
Thus a uniform spanning tree of $X$ projects to a random spanning
tree of $L$ with conductances $w_e$.
It follows that $|V(L)|\ge5$. Indeed, the only possibility on
four or fewer vertices is $K_4$. Every link would then have two
cubic ends and hence tree probability greater than $1/2$
by~\eqref{marg}. The six probabilities would sum to more than three,
whereas every spanning tree has three edges.

\subsection{Splitting spanning tree probabilities between endpoints}\label{allocation}

We want to split the tree probability of each edge between its ends
so that every vertex receives at least one unit. At a cubic vertex
the individual bounds in~\eqref{marg} do not guarantee this under
equal division. Even for three $\PP$ links they give only
$3(5/8)/2=15/16$. We therefore estimate the three probabilities
together and allow unequal shares at edges with one cubic end.

For each edge $e$ of $L$, let $p_e$ be its tree probability with
the conductances in~\eqref{links}. For each cubic vertex $v$, set
\[
    h_v=\tfrac12\sum_{e\ni v,\ e\text{ of type }\PP}p_e
              +\sum_{e\ni v,\ e\text{ of type }\RR}p_e.
\]
The next lemma records the four local estimates deduced
from~\eqref{eligiblebound}; here all degrees are taken in $L$.
We first show how they yield the desired split, and prove them in
Sections~\ref{three}--\ref{quartic}.

\begin{lemma}[Local estimates]\label{local}
For $X$ and $L$ as above, the following assertions hold.
\begin{enumerate}
\item At a cubic vertex $v$ let $i$ count the $\RR$ links and let
$k$ count the $\PP$ links to neighbours of degree at least four.
Then
\begin{equation}\label{share}
                         h_v>1+\frac{i}{6}-\frac{5k}{144}.
\end{equation}
\item No $\RR$ link joins two cubic vertices.
\item A vertex of degree five has at most three $\RR$ links.
\item A vertex of degree four has at most one $\RR$ link.
\end{enumerate}
\end{lemma}

\subcase{How to split the probabilities}
On an edge with exactly one cubic end, we reserve $a$ units for the
other end if the edge is of type $\PP$ and $b$ if it is of type
$\RR$. To cover a vertex with six $\RR$ links and a vertex with
three $\PP$ links and one $\RR$ link, take $6b=3a+b=1$. Thus
$a=5/18$ and $b=1/6$. For $e=uv$, order the ends so that $u$ is
cubic whenever exactly one end is cubic. The shares are
\[
\begin{array}{lcc}
\toprule
 & u & v\\
\midrule
 d(u)=3<d(v),\ e\text{ of type }\PP & p_e-5/18 & 5/18\\
 d(u)=3<d(v),\ e\text{ of type }\RR & p_e-1/6  & 1/6\\
 \text{both ends cubic or neither cubic} & p_e/2 & p_e/2\\
\bottomrule
\end{array}
\]
All entries are nonnegative by~\eqref{marg}, and the two shares
sum to $p_e$ in each row.

At a cubic vertex all $\RR$ links lead to higher-degree neighbours
by part~(2). Each of the $k$ links in part~(1) contributes an extra
$p_e/2-5/18\ge5/16-5/18=5/144$ over half its probability,
by~\eqref{marg}. Thus the total share of $v$ is at least
$h_v-i/6+5k/144$, which exceeds one by~\eqref{share}.

At a vertex of degree at least four, each $\PP$ link contributes
at least $5/18$ and each $\RR$ link at least $1/6$, even under an
equal split by~\eqref{marg}. Part~(4) therefore gives at least
$3(5/18)+1/6=1$ at degree four. Part~(3) gives at least
$2(5/18)+3/6>1$ at degree five. At higher degrees even six
contributions of $1/6$ suffice.
Summing now gives the contradiction
\[
                     |V(L)|\le\sum_e p_e=|V(L)|-1 .
\]
Thus Lemma~\ref{local} implies~\eqref{pure} and hence
Proposition~\ref{gap}. Parts (1) and (3) use three terminals.
Parts (2) and (4) require four.

\section{Local comparisons of orientations and spanning trees}\label{tools}

Fix $X=2K$ and $L$ as in Section~\ref{doubled}. We shall compare
several ways of filling in the same part of $X$. The exterior
remains fixed, so the three counts for each replacement are
linear forms in the same three families of exterior counts.
Lemma~\ref{weighted} uses the orientation counts to bound a
weighted sum of tree counts from above. To rule out a configuration
we obtain a conflicting lower bound for the same sum from the tree
probabilities.

\subsection{Terminal partitions and normalised counts}\label{counts}

Remove a local configuration, leaving a connected exterior $F$.
The vertices shared by the exterior and the configuration are the
terminals. For each partition $\pi$ of the terminals identify the
vertices of each block, retaining loops, and put
\[
 a_\pi=\frac{A(F/\pi)}{A(X)},\qquad
 c_\pi=\frac{C(F/\pi)}{C(X)},\qquad
 b_\pi=\frac{\tau(F/\pi)}{\tau(X)} .
\]
Coarsening a partition can only decrease $a_\pi$ and increase
$c_\pi$, by lifting and projecting orientations, respectively.

For an eligible comparison $i$, divide each of its three counts by
the corresponding count of $X$ to obtain $A_i,C_i,T_i$. Thus the
upper-case letters refer to the whole comparison graph and the
lower-case letters to quotients of the exterior. An asterisk denotes
the original configuration, so $A_*=C_*=T_*=1$.
The three counts are linear forms in the columns
$\va=(a_\pi)_\pi$, $\vc=(c_\pi)_\pi$ and $\vb=(b_\pi)_\pi$,
respectively. For each type of link, the three pairs below give
the separating and joining coefficients in~\eqref{links} for
$A,C,\tau$, respectively.
\begin{equation}\label{pairs}
 \PP:\ (1,1),(1,3),(1,2),\qquad
 \RR:\ (3,1),(5,9),(4,4).
\end{equation}
We derive the rule for combining links directly from the subset
expansion. For a connected graph $Y$, write $\kappa(B)$ for the
number of components of $(V(Y),B)$, including isolated vertices.
Then
\[
 T_Y(x,y)=\sum_{B\subseteq E(Y)}
 (x-1)^{\kappa(B)-1}(y-1)^{|B|-|V(Y)|+\kappa(B)} .
\]
In a digon the empty subset separates the ends, either edge alone
joins them, and the two edges together add a cycle. Its pair of
coefficients is $(1,2+(y-1))=(1,1+y)$. For two digons in series,
if neither digon joins its ends, the internal vertex is isolated.
Either digon may be the only one to join its ends, and the whole
link joins its ends precisely when both digons do. The pair is
\[
        \bigl((x-1)+2(1+y),\,(1+y)^2\bigr).
\]

Choose a set of joining links. Multiply their joining coefficients
by the separating coefficients of all remaining links. Form the
local graph on the terminals and the new centres, including any
isolated centres, with one edge for each joining link. The internal
vertex of each $\RR$ link has already been accounted for in its
coefficient. Let $\pi$ be the induced terminal partition, $i$ the
number of components without a terminal and $j$ the cycle rank of
the local graph. Multiply the product by the coordinate for $\pi$
and, for $A,C,\tau$ respectively, by the corresponding entry of
\[
         \bigl((-1)^j,\,(-1)^i,\,\mathbf1_{\{i=j=0\}}\bigr).
\]
Indeed, for a fixed subset of exterior edges, contract a spanning
forest of the joining links. The resulting graph consists of the
exterior subset in $F/\pi$, together with $i$ isolated vertices
and $j$ loops. Contraction of the forest preserves the component
count and nullity. Thus the extra factor in the Tutte subset
expansion is $(x-1)^i(y-1)^j$. An isolated centre contributes
$\eta=1,-1,0$ in the three evaluations, respectively. Summing the
terms in the original tree row in which a specified link joins its
ends gives its tree probability.

\subcase{A three-terminal example}
Consider the star with two $\PP$ arms to terminals $0,1$ and an
$\RR$ arm to terminal $2$. For the tree count, the numbers of
separating and joining choices are $(1,2),(1,2),(4,4)$.
Use vertical bars to separate blocks of a partition.
At least one arm must join its ends to avoid isolating the centre.
For just one joining arm the three possible contributions are
$8,8,4$. For two joining arms they are $16,8,8$, in the order
$01,02,12$. Joining all three contributes $16$. Thus
\[
  T_*=20b_{0|1|2}+16b_{01|2}
        +8b_{02|1}+8b_{12|0}+16b_{012}.
\]
Replacing the two coordinates $b_{02|1}$ and $b_{12|0}$ by their
mean gives the row $(20,16,16,16)$ used in Section~\ref{cubic}.

\subsection{A weighted comparison inequality}\label{weights}

\begin{lemma}[Weighted comparison]\label{weighted}
Let $\vA,\vC,\vT$ be the vectors of normalised counts for a finite
family of eligible comparisons. Each entry may also be an average
over eligible labellings, with the same averaging weights for all
three counts. Then
\begin{equation}\label{budget}
 (\gamma\cdot\vT)^2\le(\alpha\cdot\vA)(\lambda\cdot\vC)
 \qquad\text{if}\quad \gamma_i^2\le\alpha_i\lambda_i,\quad
   \gamma_i,\alpha_i,\lambda_i\ge0 .
\end{equation}
\end{lemma}
\begin{proof}
For a fixed labelling, the comparison ratio is
$\rho_0 A_iC_i/T_i^2\ge\rho_0$, so $T_i\le\sqrt{A_iC_i}$.
For averages over labellings, Cauchy--Schwarz gives
$\mathbb E T_i\le\mathbb E\sqrt{A_i C_i}
\le\sqrt{\mathbb E A_i\,\mathbb E C_i}$.
A second application gives
\[
 \sum_i\gamma_iT_i\le
 \sum_i\sqrt{\alpha_i A_i}\sqrt{\lambda_i C_i}
 \le\sqrt{(\alpha\cdot\vA)(\lambda\cdot\vC)} .\qedhere
\]
\end{proof}

In particular, we may average each of the three counts over the
same labellings before applying~\eqref{budget}. This step uses
Cauchy--Schwarz because averaging does not commute with taking the
ratio $\rho$.

The calculation at a degree-two vertex in Section~\ref{ind} uses
the same algebra as Lemma~\ref{weighted} with two terms. In that
calculation induction bounds the entries of
$\beta^{(N-1)/2}(\tau,\tau(D))$ using $(A,A(D))$ and
$(C/\beta^j,C(D))$. The weights
$\gamma=(3,1)$, $\alpha=(2,1)$ and $\lambda=(9/2,1)$ recover the
Cauchy--Schwarz step in that calculation.

In the applications, $\gamma$ is chosen so that a bound on local
tree probabilities gives a lower bound on $\gamma\cdot\vT$.
The vectors $\alpha$ and $\lambda$ are then chosen to satisfy the
coordinate conditions in~\eqref{budget} while keeping both
orientation sums small.

\subsection{Edge inclusion and omission in a random spanning tree}\label{current}

For clarity we recall the transfer-current identities used below
(cf.~\cite[Chapter~4]{LP}). In a connected weighted graph orient the
edges arbitrarily and let $B$ be a reduced incidence matrix with its
columns multiplied by the square roots of the conductances. Write
$J=B\trans(BB\trans)^{-1}B$. For a set of edges $S$ the probabilities
that a random spanning tree contains all or none of $S$ are
$\det J_S$ and $\det(I-J_S)$, respectively, where $J_S$ denotes the
principal submatrix. Indeed, the matrix-tree theorem and
$\det(I+UV)=\det(I+VU)$ give
\[
 \mathbb E\prod_{e\text{ in the tree}}(1+z_e)
 =\frac{\det(B(I+\diag(z))B\trans)}{\det(BB\trans)}
 =\det(I+\diag(z)J).
\]
Comparing coefficients gives the inclusion formula. Setting
$z_e=-1$ on $S$ and zero elsewhere gives the omission formula.
If all the edges at a vertex are oriented outwards and have
conductances $w_i$, the vector with entries $\sqrt{w_i}$ on the
arms and zero elsewhere is a weighted gradient. Since $J$ is the
orthogonal projection onto the space of weighted gradients, its
restriction to the arms fixes this vector. We also denote the
restriction by $J$ and put $\overline J=I-J$. Both matrices are positive
semidefinite.

We shall also use the effect of adding a unit edge between $i$ and
$j$. If $d$ is its reduced incidence vector and $P=BB\trans$, the
matrix determinant lemma gives
\[
 \frac{\det(P+dd\trans)-\det P}{\det P}
     =d\trans P^{-1}d=r_{ij},
\]
where $r_{ij}$ is the effective resistance in the original network.
Thus $r_{ij}$ is the weight of trees using the new edge divided by
the tree sum \emph{before} the addition.

\subcase{Recovering probabilities by differentiation}
Give each edge of a set $S$ the same variable conductance $q>0$,
leaving all other conductances fixed. For the weighted tree sum
$Z(q)$, differentiation gives
\[
 q\frac{d}{dq}\log Z(q)=
 \frac{\sum_T |T\cap S|\prod_{e\in T}w_e}
      {\sum_T\prod_{e\in T}w_e}
 =\sum_{e\in S}p_e .
\]
Here $T$ runs over the spanning trees. Each term contains one factor
of $q$ for each edge of $T\cap S$. The separating multiplicities in
the projection of Section~\ref{linkbounds} are fixed factors and so
drop out of the logarithmic derivative. If we retain just the first
digon of an $\RR$ arm, we vary the conductance of that digon alone.
Its tree probability is $(1+p_{\RR})/2$ by Section~\ref{linkbounds}.

\subsection{Tree counts with four terminals}\label{response}

The original configurations in Sections~\ref{centres}
and~\ref{quartic} are invariant under two independent swaps of
terminal pairs. Fixing $F$ and its terminal labels while varying only how each
replacement attaches allows us to average over these swaps
regardless of the structure of $F$. On the orientation
side this amounts to taking means of quotient counts. On the
tree side it eliminates all nonprincipal minors from the
determinant expansion.

Choose coordinates for the four terminal potentials modulo constants.
Eliminating the internal vertices of a network by a Schur complement
of its Laplacian gives a quadratic form in these three coordinates.
Its matrix is the \emph{response matrix}. A link of conductance $w$
between potentials $v,v'$ contributes $w(v-v')^2$. Eliminating a
centre with incident conductances $w_j$ gives a pivot $\sum_j w_j$
and adds a link of conductance $w_jw_k/\sum_\ell w_\ell$ between
each pair of its neighbours $j,k$.

Let $\Lambda$ be the response matrix of $F$, and $M_*,M_i$ those
of the original configuration and replacement $i$, respectively.
Each component of the local network meets a terminal, so the
internal block can be eliminated. Write $h_*$ and $h_i$ for the
products of the elimination pivots and the separating multiplicities
of the links in the respective configurations.
Set
\[
 U=(\Lambda+M_*)^{-1},\qquad D_i=M_i-M_* .
\]
Let $\widehat T_i$ denote the normalised tree count for one fixed
labelling of replacement $i$. The matrix-tree theorem gives
\[
 h_*\widehat T_i
 =h_i\frac{\det(\Lambda+M_i)}{\det(\Lambda+M_*)}
 =h_i\det(I+UD_i).
\]
Indeed, in orthonormal coordinates on the space of potentials of
sum zero, each cofactor of the terminal Laplacian is one quarter of
its determinant on that space. This factor, the exterior pivots
and the determinant factors from any change of coordinates cancel
in the ratio.

\begin{lemma}[Averaging over terminal swaps]\label{swaps}
Suppose the two swaps change the signs of two different coordinates
independently, fixing the third, and leave $M_*$ invariant. Write
$B[S]$ for the principal submatrix of $B$ on $S$, with empty
determinant one. Averaging $\widehat T_i$ over the four choices of
swaps gives
\begin{equation}\label{averaged}
 h_*T_i=h_i\sum_{S\subseteq\{1,2,3\}}
                 \det U[S]\,\det D_i[S].
\end{equation}
\end{lemma}
\begin{proof}
For a diagonal sign matrix $E$ representing the swaps, the difference
$D_i$ becomes $ED_iE$ while $U$ stays fixed. Relabelling the
terminals leaves $h_i$ unchanged. In the Cauchy--Binet
expansion of $\det(I+UED_iE)$, a minor of $D_i$ with row set $S$
and column set $R$ acquires the factor
$\prod_{j\in S}E_{jj}\prod_{j\in R}E_{jj}$.
Averaging annihilates the term unless $S$ and $R$ agree on both
coordinates whose signs vary. Since $|S|=|R|$, they then agree on
the third coordinate too. The surviving terms give~\eqref{averaged}.
\end{proof}

\section{Spanning tree probabilities at vertices of degree three or five}\label{three}

We prove two of the estimates needed to give each vertex of $L$
at least one unit. At a cubic vertex we bound the combined tree
probabilities of all three links, as in Lemma~\ref{local}(1).
At a vertex of degree five we compare two arms at a time to show
that at most three links have conductance one, as in
Lemma~\ref{local}(3). Both arguments use only three terminals.

\subsection{The probability share of a cubic vertex}\label{cubic}

Remove a cubic vertex $v$ and its incident links. When we truncate
an $\RR$ arm, we remove only the digon at $v$ and leave the other
digon in the exterior. The terminals are distinct because $L$ is
simple. Since $L$ is a block, $L-v$ is connected, and simplicity
gives $\delta(L-v)\ge2$. Hence the underlying graph of the exterior
is a subdivision of $L-v$ with possibly some pendant edges.
It is a simple graph containing a cycle. Each replacement uses at
most as many digons as the star. The only comparison obtained by
identification merges three pairwise nonadjacent terminals. This
creates no loop and increases the cycle rank by two.

Write $h=h_v$ and use $i,k$ from Lemma~\ref{local}(1).
Label two arms of the same type $0,1$ and the remaining arm $2$.
Let $p_j$ be the tree probability of arm $j$ in $L$. In each of
the three evaluations we use the coordinates
\[
 D=0|1|2,\qquad S=01|2,\qquad
 M=\text{mean of }02|1\text{ and }12|0,\qquad I=012 .
\]
A subscript on a link specifies its endpoints. In particular
$\RR_M$ denotes an average over two placements of a single link,
so $T_{\RR_M}=4(b_D+b_M)$. When all three arms have the same
type, $B$ denotes the mean of the three pair coordinates.
We shall use
\begin{equation}\label{threeA}
 2a_D-a_S-2a_M+a_I\ge0 .
\end{equation}
Indeed, identifying a single block preserves acyclicity exactly
when its vertices are pairwise incomparable in the reachability
order. An acyclic orientation of $F$ with $j$ comparable terminal
pairs therefore contributes $2-(3-j)+\mathbf1_{\{j=0\}}\ge0$
to the left-hand side before normalisation.

\subcase{Three $\PP$ links}
Let $m=p_0+p_1+p_2$ and let $r$ be the probability that all
three arms join. The restriction of $J$ to the arms has trace $m$
and one eigenvalue equal to one. The remaining two eigenvalues
are nonnegative and sum to $m-1$, giving $r=\det J\le(m-1)^2/4$.
Compare with a digon on a uniformly chosen
pair and with identification of all three terminals. The latter is
eligible since the neighbours are pairwise nonadjacent by the exclusion
of triangles in $K$. In coordinates $D,B,I$ the original rows are
$(4,3,1),(8,27,27),(6,12,8)$. Hence
\[
 T_{\PP_B}=(1-r)/6,\quad T_I=r/8,\quad
 5A_*-18A_{\PP_B}-4A_I=2a_D-3a_B+a_I\ge0 .
\]
The two tree counts depend only on $r$. We choose the weights
so that their weighted sum decreases with $r$, while the bound
on the acyclic counts above controls the first factor in~\eqref{budget}.
Apply~\eqref{budget} with
$\gamma=(42,8)$, $\alpha=(18/5,4/5)$ and $\lambda=(490,80)$.
Then $\gamma\cdot\vT=7-6r$ and $\alpha\cdot\vA\le1$.
Writing $\xi=c_D/c_B$ and $w=c_I/c_B$ gives
\begin{equation}\label{ppp}
 (7-6r)^2\le\frac{490\xi+1470+80w}{8\xi+27+27w}.
\end{equation}
The fraction increases in $\xi$ and decreases in $w$.
If $k=0$, all three terminals have degree four in $F$. Apply
Lemma~\ref{merge}(3) first to any pair and then to the merged
vertex and the remaining terminal, whose degrees are eight and
four. Averaging gives $\xi\le98/127<7/9$ and $w\ge23/20$.
If $k=1$, two of the three neighbours are cubic in $L$, so each
pair contains a terminal of degree four in $F$ and
Lemma~\ref{merge}(1) gives $\xi\le7/8$. Always $\xi\le1\le w$.

For $k=0$, $k=1$ and $k\ge2$, substituting $(7/9,23/20),(7/8,1),(1,1)$
bounds the fraction strictly below $(11/2)^2,(57/10)^2,(23/4)^2$,
respectively. But if~\eqref{share} fails, then $m=2h\le2-5k/72$.
Hence $r\le(1-5k/72)^2/4$, making $7-6r$ at least
$11/2,57/10,23/4$ in the same three cases. This contradicts~\eqref{ppp}.

\subcase{One $\RR$ link}
The exceptional arm has conductance one. We separate its contribution
from the difference between the other two arms by working on a
two-dimensional subspace.
For $\PP\PP\RR$ compare with $(\RR_M,\PP_S,\RR_S,\PP\PP\PP)$.
The original star and the all-$\PP$ star have rows
\begin{align*}
 \PP\PP\RR:\ & (10,3,2,1),\quad (34,45,54,81),\quad (20,16,16,16),\\
 \PP\PP\PP:\ & (4,1,2,1),\quad (8,9,18,27),\quad (6,4,8,8).
\end{align*}
Use the weights
\[
 \gamma=(12,30,4,5),\qquad \alpha=(3,6,1,2),\qquad
 \lambda=(48,150,16,25/2).
\]
Put $s=7/8$ if $k=0$ and $s=1$ otherwise. Then
\[
 (c_D,c_S,c_M,c_I)\le c_I(s^2,1,s,1).
\]
When $k=0$, merge either $\PP$ terminal with the $\RR$ terminal
and then merge the remaining $\PP$ terminal. The $\PP$ terminal
used at each step has degree four, so Lemma~\ref{merge}(1)
applies twice after cancelling any common loop factors. For $k>0$
use monotonicity.

By~\eqref{threeA},
\[
 11-4\alpha\cdot\vA=3(2a_D-a_S-2a_M+a_I)\ge0.
\]
Moreover
\[
 2\lambda\cdot\vC=1140c_D+1413c_S+1314c_M+675c_I
 \le K_s:=\frac{1140s^2+1314s+2088}{34s^2+54s+126}.
\]
Indeed, $K_s<22$ so the first three coefficients of $2\lambda\cdot\vC-K_s C_*$ are
positive. Substituting the preceding upper bounds makes the difference zero.
Consequently $20\gamma\cdot\vT\le\sqrt{550K_s}$.

On the three outward arms $\overline J$ annihilates $(\sqrt2,\sqrt2,1)$.
For its orthogonal complement take the normalised projection of
the coordinate vector of arm $2$ and $(1,-1,0)/\sqrt2$.
The squared length of the projection before normalisation is $4/5$.
By~\eqref{marg}, $p_2>7/15$. The diagonal entries of the
restriction are
\[
 x=\tfrac54(1-p_2)\le2/3,\qquad y=2-p_0-p_1-x/5.
\]
The number of omitted arms has generating function
$\det(I+(z-1)\overline J)$, by the omission formula. The coefficient of
$z^2$ is the determinant $m$ of the two-dimensional restriction.
Exactly two arms are omitted when only one joins, so
$m=20b_D\le xy$. In the example of Section~\ref{counts}, omitting
arm $2$ leaves either one of the first two arms or both of them.
To find $p_0+p_1$, count a choice twice if both arms $0,1$ join,
once if just one joins, and zero times otherwise. Thus
\[
 1-p_2=16b_D+16b_S,\qquad
 p_0+p_1=16b_D+32b_S+16b_M+32b_I .
\]
Using $1=T_*=20b_D+16b_S+16b_M+16b_I$ now gives the rows
$(20,20,0,0)$ and $(20,-4,16,0)$ for $x$ and $y$, respectively.
Together with the comparison rows they give
\[
 20\gamma\cdot\vT=50+68x+60y-54m\ge 50+68x+(60-54x)y .
\]
If $h=2-9x/10-y/2\le7/6-5k/144$, this gives
\[
 20\gamma\cdot\vT\ge50+68x+(60-54x)(5/3+5k/72-9x/5).
\]
This convex quadratic decreases up to $x=2/3$, since its derivative
there is at most $-2/5$. Its endpoint value is $1598/15+5k/3$.
This exceeds $\sqrt{550K_s}$ by squaring, using $K_{7/8}<392/19$
when $k=0$ and $K_1<85/4$ when $k\ge1$.
Thus~\eqref{share} holds.

\subcase{Two or three $\RR$ links}
Retain two $\RR$ arms in full, and retain only the first digon on
the third arm. If this truncates an $\RR$, its remaining digon is
pendant in $F$. The retained star has type $\RR\RR\PP$. Let
$\widetilde h$ be the sum of the two full-arm probabilities and half the
probability of the retained digon. Compare with
$(O,\RR_M,\PP\RR\PP,\RR_S)$, where $O$ denotes the exterior $F$
alone, averaging over the swap of $0,1$.
In the order $D,S,M,I$, the rows for the two stars are
\begin{align*}
 \RR\RR\PP:\ & (24,1,6,1),\quad (140,81,270,243),\quad (64,16,64,32),\\
 \PP\RR\PP:\ & (10,1,4,1),\quad (34,27,72,81),\quad (20,8,24,16).
\end{align*}
For example, the two full arms each contribute $16b_D$ when
joining alone, and the retained digon contributes $32b_D/2$.
Weighting the other entries in the same way gives the row
$(48,32,96,80)$ for $\widetilde h$. Matching $2\gamma\cdot\vT=7/2-\widetilde h$ gives
$\gamma=(24,10,1,1)$. Take $\alpha=(12,10,2,1)$ and
$\lambda=(48,10,1/2,1)$.
By~\eqref{threeA} and monotonicity,
\begin{align*}
83-30\alpha\cdot\vA
 &=7(2a_D-a_S-2a_M+a_I)+28(a_D-a_M)+16a_I\ge0,\\
16-38\lambda\cdot\vC
 &=441(c_S-c_D)+468(c_I-c_M)+1881(c_I-c_D)+2c_D\ge0.
\end{align*}
Thus $(\gamma\cdot\vT)^2\le(83/30)(8/19)<(13/12)^2$, giving $\widetilde h>4/3$.
If $i=2$ then $h=\widetilde h$, proving~\eqref{share}.

If $i=3$, the exposed terminal has degree two in $F$, so
$c_D\le c_I/2$ by Lemma~\ref{merge}(1). The entries of the
original strong row sum to $734$, so $1\le734c_I$. Consequently
$1881(c_I-c_D)\ge1881/1468>1$, so
$\lambda\cdot\vC<15/38$. Thus
$(\gamma\cdot\vT)^2<83/76<(17/16)^2$ and $\widetilde h>11/8$.
Truncating arm $j$ changes its contribution from $p_j$ to
$(1+p_j)/4$. Averaging $\widetilde h$ over the three choices now gives
$(3h+1)/4>11/8$, hence $h>3/2$.
This proves Lemma~\ref{local}(1) in all cases.

\subsection{Pairs of arms at a vertex of degree five}\label{five}

Suppose a vertex $v$ of degree five has at least four $\RR$ arms.
Choose four of them and denote their index set by $B$. Write $w,p$ for the conductance and
tree probability of the fifth arm, of either type. By~\eqref{marg},
\[
 w(1-p)>\frac9{20},
 \qquad\text{since}\quad 2(1-31/40)=1-11/20=9/20.
\]
For each of the six pairs $i,j$ in $B$ we shall bound $3J_{ij}$
from below by $1-(p_i+p_j)/2$ minus a constant $\theta$.
As the summation at the end of the proof shows, these six strict
bounds give $w(1-p)<4\theta$. Thus $\theta=9/80$ suffices to
contradict the preceding inequality.

For a pair $i,j$ in $B$, remove the links $vi,vj$ and their
internal vertices. The terminals are $v,i,j$. The exterior remains
connected since $L$ has no two-edge cut. Simplicity and $d(v)=5$
give $n=|V(L)|\ge6$, so $|E(L)|-2\ge3n/2-2\ge n$.
The underlying exterior is therefore simple and contains a cycle.

For this argument the averaged pair is the one involving $v$.
In order, coordinates $0,1,2,3$ denote the discrete partition,
the mean of the two identifications $v=i$ and $v=j$, the
identification $i=j$, and identification of all three terminals.

For comparison 1 shorten one of the two arms to $\PP$. For comparison 2
replace both arms by a single $\PP$ between $v$ and $i$. For comparison 3
introduce a new centre with arms $\PP,\PP,\RR$ ending at $v,i,j$,
respectively. Each replacement uses at most four digons.
Averaging~\eqref{pairs} over the swap of $i,j$ gives
Table~\ref{tab:pair}. For example, in comparison 3 the acyclic
coefficients on the pairs $vi,vj,ij$ before averaging are
$3,1,1$. The coefficients on coordinates 1 and 2 are therefore
$3+1=4$ and $1$, respectively.

\begin{table}[htbp]
\caption{Coefficients for the original pair of arms ($*$) and the three
replacements, in coordinate order $0,1,2,3$}\label{tab:pair}
\centering
\begin{tabular}{@{}cccc@{}}
\toprule
 & $A$ & $C$ & $\tau$\\
\midrule
$*$ & $(9,6,0,1)$ & $(25,90,0,81)$ & $(16,32,0,16)$\\
$1$ & $(3,4,0,1)$ & $(5,24,0,27)$ & $(4,12,0,8)$\\
$2$ & $(1,1,0,0)$ & $(1,3,0,0)$ & $(1,2,0,0)$\\
$3$ & $(10,4,1,1)$ & $(34,72,27,81)$ & $(20,24,8,16)$\\
\bottomrule
\end{tabular}
\end{table}

\subcase{An upper bound from orientations}
We need only
\[
                      c_0\le\tfrac{15}{16}c_1,\qquad
                      c_2\le\tfrac{15}{16}c_3 .
\]
For the first inequality, compare $F$ with the graph obtained by
merging $v$ with one specified outer terminal, then average over
the two choices. For the second, identify $i$ with $j$ on both
sides before merging $v$ with the resulting terminal.
Apply simultaneous deletion--contraction as in Lemma~\ref{merge},
leaving the three remaining links at $v$ intact, including all
their internal vertices. Every edge we expand avoids $v$, so
the extra identification preserves ordinary edges. Loops in the
common exterior contribute the same factor of two on both sides.
A branch with zero strong count before the merge already satisfies
the desired bound.

In every remaining branch, group the three arms according to their
outer ends. At least one arm ends at the prescribed terminal,
since the branch is connected. Every other group meets the rest
only at $v$ and contributes a common factor. We need the fraction
of orientations lost in the group at the prescribed terminal.

After the merge a $\PP$ link admits four orientations and an $\RR$
link admits fourteen, excluding a source or sink at its internal vertex.
Before merging, exactly one of the four orientations of a $\PP$ link
allows passage in a prescribed direction only. For an $\RR$ link there
are $3^2-2^2=5$ such orientations, since both digons must allow
passage in that direction and at least one must forbid the reverse.
Strong connectivity fails when the entire group permits passage only
in the same direction. The fraction lost is the product of the
corresponding fractions over the group, multiplied by two.
Each fraction is less than one, so extending the product to all
three arms gives a lower bound on the loss.
At least two arms are of type $\RR$, and $5/14>1/4$. The loss is
therefore at least $2(5/14)^2(1/4)>1/16$.

Use~\eqref{budget} with
\[
 \gamma=(16,70,11),\qquad \alpha=(9,20,8),\qquad
 \lambda=(256/9,245,121/8).
\]
The rows of Table~\ref{tab:pair} give
\begin{align*}
 \alpha\cdot\vA-15&=8(a_2-a_0)+2(a_3-a_1)\le0,\\
 \lambda\cdot\vC-707/24&\le(1295c_1-1299c_3)/128\le0 .
\end{align*}
For the second line, the coefficients of
$\lambda\cdot\vC-(707/24)C_*$ are
\[
 (11881/72,-1735/12,3267/8,-393).
\]
Substitute the upper bounds for $c_0,c_2$ in the two positive
terms and use $c_1\le c_3$. Hence
\[
 (\gamma\cdot\vT)^2\le15\cdot707/24
     =(21+1/48)^2-1/2304<(21+1/48)^2 .
\]

\subcase{A lower bound from the tree probabilities}
Write $x=1-(p_i+p_j)/2$ and $t=J_{ij}$ for the outward arms,
and let $m$ be the probability of omitting both. The original row
gives $m=16b_0$ and $x=16(b_0+b_1)$. To compute $r_{ij}$, add
a unit edge $ij$ and count the trees using it, normalising by
the original tree sum as in Section~\ref{current}. The two arms
cannot both join in such a tree. If neither joins, the contribution
is $16b_2$. If exactly one joins, the two choices contribute
$32b_3$ in total. Thus $r_{ij}=16b_2+32b_3$.
Both arms have unit conductance, so the difference of their outward
incidence vectors is an incidence vector of $ij$. Polarisation
gives $2t=p_i+p_j-r_{ij}$, whence $t=16b_1-8b_2$.
Substituting in the weighted sum and using the omission formula gives
\[
 \gamma\cdot\vT=19+\frac{41}4x-\frac{57}8m-11t,\qquad
 m=(1-p_i)(1-p_j)-t^2\le x^2-t^2 .
\]
We claim that
\begin{equation}\label{pairbound}
                   3J_{ij}>x-\frac9{80}.
\end{equation}
By~\eqref{marg}, $9/20<x<9/16$. If $t\le t_x=(x-9/80)/3$,
the lower bound obtained by replacing $m$ by $x^2-t^2$ decreases
in $t$ up to $t_x\le3/20$. Hence
\[
 \gamma\cdot\vT\ge F(x):=19+\frac{41}4x-\frac{57}8(x^2-t_x^2)-11t_x .
\]
The quadratic $48(F(x)-21)-1$ is concave and has values
$47/640$ and $109/3200$ at the two endpoints. This contradicts
the orientation bound and proves~\eqref{pairbound}.

Finally let $\mathbf1_B$ denote the indicator of the four arms and
let $e_5$ correspond to the fifth arm. The identity
$\overline J(\mathbf1_B+\sqrt{w}\,e_5)=0$ gives
$\mathbf1_B\trans \overline J\mathbf1_B=w\overline J_{55}=w(1-p)$.
Each $1-p_i$ occurs in three pairs with coefficient $1/2$ in $x$.
Summing~\eqref{pairbound} over all six pairs and dividing by
three gives
\[
 \sum_{\{i,j\}\subset B}J_{ij}>
 \tfrac12\sum_{i\in B}(1-p_i)-2\cdot\tfrac9{80}.
\]
Substituting in the quadratic form gives
\[
 w(1-p)=\sum_{i\in B}(1-p_i)-2\sum_{\{i,j\}\subset B}J_{ij}
                    <4\cdot\frac9{80}=\frac9{20}.
\]
This contradiction proves Lemma~\ref{local}(3).

\section{Spanning tree bounds for adjacent cubic vertices}\label{centres}

The estimate at a cubic vertex in Section~\ref{allocation} relies
on receiving $p_e-1/6$ from each incident $\RR$ link $e$. If both
ends were cubic, the two shares would exceed $p_e$, since
$p_e>1/2$ by~\eqref{marg}. We prove Lemma~\ref{local}(2) by ruling
out such a link in $L$. The two vertices have four other incident links
in total. We first derive a bound for orientations with four
terminals that we will also use in Section~\ref{quartic}.

\subsection{Nonnegative weights for the terminal partitions}\label{signsection}

We now group the terms of the Tutte expansion by the partition
induced by the exterior edges. The resulting weights are
nonnegative, so we can compare coefficients one partition at a
time. We give a direct cancellation argument for both evaluations.
For the general splitting formula with nonnegative polynomial
coefficients, see Ok~\cite[Theorem~2.2.6]{Ok}.

For a subset $B$ of the edges of $F$ consider the spanning subgraph
$(V(F),B)$. Write $\sigma(B)$ for the partition it induces on the
four terminals, $k_0(B)$ for the number of its components containing
no terminal and $\nu(B)$ for its nullity (the number of edges minus
the number of vertices plus the number of components).
For each partition $\sigma$ put
\[
 m^A_\sigma=\sum_{\sigma(B)=\sigma}(-1)^{\nu(B)},\qquad
 m^C_\sigma=\sum_{\sigma(B)=\sigma}(-1)^{k_0(B)} .
\]
Both weights are nonnegative. To see this for $m^A_\sigma$, fix a
linear order on the edges. Call an edge eligible if it is the least
edge of a cycle whose other edges are present. Toggle the greatest
eligible edge, adding it if absent and deleting it if present. Since
eligibility depends only on greater edges, the same edge is selected
after the toggle. The toggle preserves all components and reverses
the sign. The unpaired sets are forests and contribute positively.

For $m^C_\sigma$, collapse the terminals to a root. In the collapsed
graph call an edge eligible if it is the least edge of a bond whose
other edges are absent. Again toggle the greatest eligible edge.
The shore away from the root contains no terminal, and the toggled
edge is the only possible selected edge across this cut. In the
original graph the toggle therefore attaches or detaches a single
component containing no terminal. This preserves $\sigma$ and changes
$k_0$ by one. For an unpaired set the complement contains no bond of
the collapsed graph. The selected edges thus connect that graph,
so $k_0=0$.

Write $|\pi|$ for the number of blocks and $\pi\vee\sigma$ for the
partition generated by both sets of identifications. For each
quotient $F/\pi$ the coefficients of $m^A_\sigma$ and $m^C_\sigma$
in the unnormalised counts are respectively
\begin{equation}\label{signs}
 \epsilon_A(\pi,\sigma)=(-1)^{4-|\pi|+|\sigma|-|\pi\vee\sigma|},
 \qquad
 \epsilon_C(\pi,\sigma)=(-1)^{1+|\pi\vee\sigma|}.
\end{equation}
Indeed the quotient removes $4-|\pi|$ vertices and
$|\sigma|-|\pi\vee\sigma|$ components. Apply the Tutte subset
expansion to this change in nullity and component count.

For a row $r$ indexed by orbits $\mathcal O$ of quotient
partitions, let each coordinate be the \emph{mean} over its orbit.
By~\eqref{signs}, the coefficient for a fixed exterior partition
$\sigma$ in evaluation $D\in\{A,C\}$, before normalisation, is
\begin{equation}\label{orbitrow}
 \sum_{\mathcal O}\frac{r_{\mathcal O}}{|\mathcal O|}
                 \sum_{\pi\in\mathcal O}\epsilon_D(\pi,\sigma).
\end{equation}
Equivalently, start with the row sum and subtract twice the
contribution of the negative signs, counting each partition with
its share of the orbit coefficient. For $A$ the discrete $\sigma$
has no negative signs. If $\sigma$ has a single
pair, the negative signs occur at all $\pi$ identifying that pair.
For a two-block $\sigma$ they occur at single pairs internal to its
blocks and at all two-block partitions other than $\sigma$.
For indiscrete $\sigma$ they occur at the single pairs and the
indiscrete partition. For $C$ multiply the row entries by
$(-1)^{|\pi|}$, use the same rule, and multiply the result by
$(-1)^{1+|\sigma|}$. For symmetrised rows it suffices to do this
for one representative of each orbit.

\subsection{Five replacements for the two cubic vertices}\label{double}

Suppose an $\RR$ link joins two cubic vertices. Remove the two centres,
their middle link and the first digon on each of the four outgoing
arms. Label the two pairs of terminals $01\mid23$. The terminals on
either side are distinct by simplicity. A terminal shared by opposite
sides would give a path of length two in $K$ avoiding the middle link,
excluded in Section~\ref{doubled}.
Every component left after deleting the two vertices from $L$
requires at least three of the four outgoing links, since $L$ has
neither a bridge nor a two-edge cut. Hence only one component
remains. Its $n=|V(L)|-2\ge3$ vertices span at least
$\lceil(3n-4)/2\rceil\ge n$ edges. The underlying exterior is
a simple subdivision of this graph with possibly some pendant
edges from truncated arms. In particular it contains a cycle.

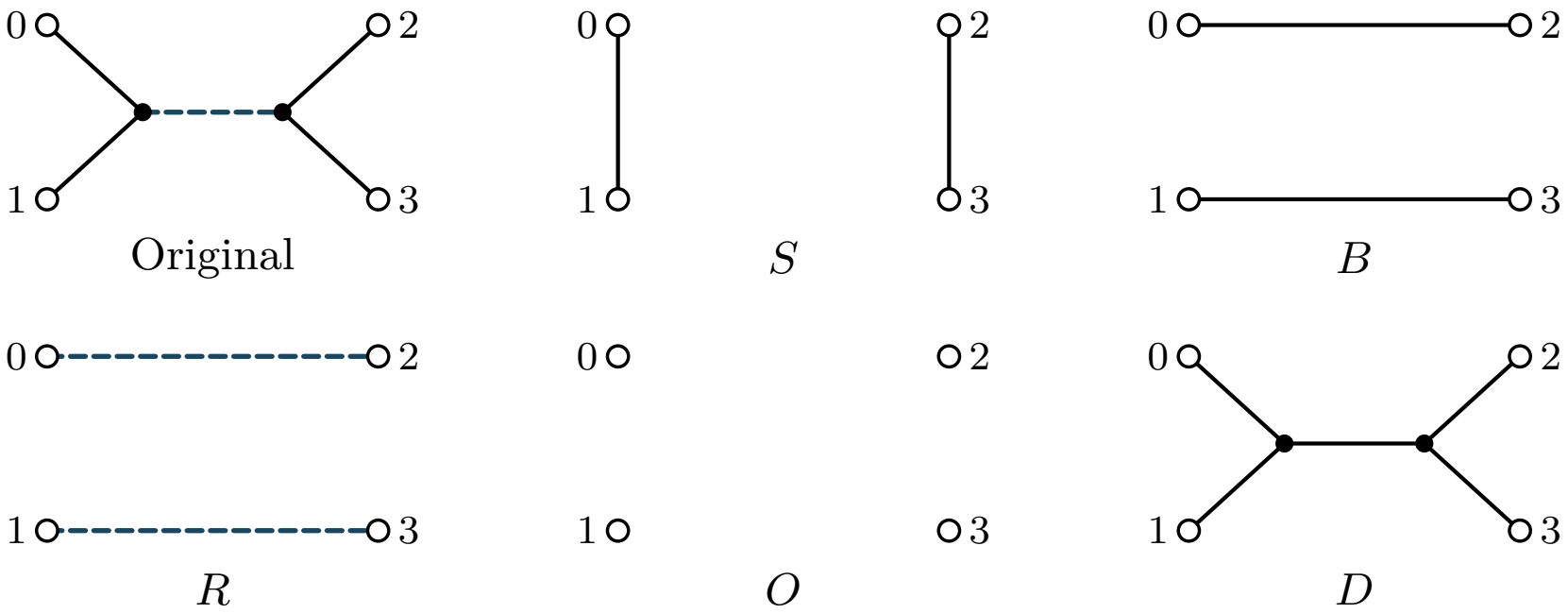
\begin{figure}[htbp]
\centering
\begin{tikzpicture}[mwgraph]
  \mwpanel{-4}{0}{Original}{\mwtwocentres{mwR}{mwP}}
  \mwpanel{0}{0}{$S$}{\draw[mwP] (t0)--(t1) (t2)--(t3);}
  \mwpanel{4}{0}{$B$}{\draw[mwP] (t0)--(t2) (t1)--(t3);}
  \mwpanel{-4}{-2.32}{$R$}{\draw[mwR] (t0)--(t2) (t1)--(t3);}
  \mwpanel{0}{-2.32}{$O$}{}
  \mwpanel{4}{-2.32}{$D$}{\mwtwocentres{mwP}{mwP}}
\end{tikzpicture}
\caption{Two cubic vertices joined by an $\RR$ link and the five
replacements. Solid lines denote $\PP$ links and dashed lines
$\RR$ links. The exterior is omitted. For $B$ and $R$ we show one
of the two cross matchings.}%
\label{fig:centres}
\end{figure}

Average within sides and under interchange of sides. Use five
comparisons, in the order $(S,B,R,O,D)$. Place $\PP$ on the two
same-side pairs for $S$. On a cross matching place $\PP$ for $B$
or $\RR$ for $R$, averaging the two matchings. Use the exterior
alone for $O$, and shorten the original middle link to $\PP$ for
$D$. All five are eligible and use at most six digons.
Figure~\ref{fig:centres} shows the local edges in each case.

\subcase{The tree counts}
Use the orthonormal basis of terminal potentials of sum zero
\[
 (1,1,-1,-1)/2,\qquad(1,-1,0,0)/\sqrt2,\qquad(0,0,1,-1)/\sqrt2 .
\]
The within-side swaps change the signs of coordinates 2 and 3
independently. Interchanging the sides leaves each family of
replacements invariant. We can therefore apply Lemma~\ref{swaps}
once we have computed the response of the original configuration.
For middle conductance $c$ and outer conductance $w$ the centre
block has diagonal $2w+c$ and off-diagonal $-c$. Eliminating
it gives a determinant factor $4w(w+c)$ and adds the response
\[
                    \diag(wc/(w+c),w,w).
\]
At $(c,w)=(1,2)$ the middle $\RR$ link contributes a separating
multiplicity of four, giving $h_*=4\cdot4w(w+c)=96$.
Thus $U=(\Lambda+\diag(2/3,2,2))^{-1}$. Put $V=\adj U$ and write
\[
 a=U_{11},\quad b=(U_{22}+U_{33})/2,\quad
 u=(V_{22}+V_{33})/2,\quad v=V_{11},\quad \Delta=\det U .
\]
By Section~\ref{current}, applying $c\partial_c$ and $w\partial_w$
to the logarithm of
\[
 4w(w+c)\det\bigl(\Lambda+\diag(wc/(w+c),w,w)\bigr)
\]
at $(c,w)=(1,2)$ gives the middle probability and the sum of the
four outer probabilities. The first is $1/3+4a/9$ and the mean
of the outer four is $5/12+b+a/18$. On a truncated arm the
retained digon has probability $(1+p_{\RR})/2$. A full $\PP$ arm
has a cubic end. In either case~\eqref{marg} gives
\[
 \frac12<\frac13+\frac{4a}9<\frac{11}{20},
 \qquad
 \frac58<\frac5{12}+b+\frac a{18}<\frac{31}{40}.
\]
It follows that $3/8<a<39/80$ and $29/160<b<27/80$.
We shall use the slightly larger closed ranges
\[
 x=1-2a/3\in[27/40,3/4],\qquad
 y=1-2b\in[13/40,51/80]\subset[2/7,2/3].
\]
Bounds on principal minors and a Schur complement give
\[
                       u\le ab,\qquad v\le b^2,\qquad \Delta\le av .
\]
For $S,O,D$ the local responses $M_i$ are $\diag(0,4,4),0,\diag(1,2,2)$,
with factors $h_i=1,1,32$. For a cross matching the diagonal of $M_i$
is $(2w,w,w)$ and the only nonzero off-diagonal entries are
$(M_i)_{23}=(M_i)_{32}=\pm w$. The factors are $1,16$ for $w=2,1$,
respectively. If $D_i=M_i-M_*$ has diagonal $(r,s,s)$ and
off-diagonal entries $(D_i)_{23}=(D_i)_{32}=\pm t$ with the rest zero,
then~\eqref{averaged} gives
\[
 \frac{96T_i}{h_i}
 =1+ra+2sb+2rsu+(s^2-t^2)v+r(s^2-t^2)\Delta .
\]
Only the principal minors on sets containing both $2$ and $3$ involve
$t^2$. Taking $t=0$ covers the three diagonal cases.
For example, the two cross matchings in $B$ give
$r=10/3$, $s=0$, $t=2$ and $h_B=1$. Their mean therefore satisfies
\[
                 96T_B=1+\tfrac{10}3a-4v-\tfrac{40}3\Delta .
\]

\subcase{Lower bounds on two intervals}
We choose the weights to make the coefficients of $u$ and
$\Delta$ nonpositive, and that of $v$ nonpositive after replacing
$\Delta$ by $av$. For weights $(s_0,b_0,r_0,o_0,d_0)$ in the order
$(S,B,R,O,D)$, the coefficients of $u$ and $\Delta$ in the weighted
sum of $96T_i$ are
\[
 \tfrac83(o_0-s_0-16r_0),\qquad
 -\tfrac83(s_0+5b_0+o_0).
\]
After the substitution, the coefficient of $v$ is at most
$3(s_0+o_0-3b_0)$ since $a\ge3/8$. These sign conditions leave
room to choose different weights on two intervals. The factors
$9y-4$ and $4-9y$ in Table~\ref{tab:corners} explain the switch
at $y=4/9$. We use
\begin{equation}\label{twog}
 \gamma_+=(36,22,1,12,0)\quad(y\ge4/9),\qquad
 \gamma_-=(76,45,0,36,2)\quad(y\le4/9).
\end{equation}
Expanding the determinants gives
\begin{align*}
 96\gamma_+\cdot\vT&=86+188a/3+64b-(320u+1264\Delta)/3+104v,\\
 96\gamma_-\cdot\vT&=221+290a/3+160b-(320u+2696\Delta)/3+268v .
\end{align*}
Replacing $u,\Delta$ by $ab,av$ gives lower bounds. Since $a\ge3/8$,
the coefficients of $v$ are now at most $104-1264/8=-54$
and $268-2696/8=-69$, respectively. We can therefore replace
$v$ by $b^2$. This gives $96\gamma_\pm\cdot\vT\ge \gamma_\pm\cdot W$
with
\[
 W=\bigl(x(2-y)^2,\ (6-5x)y(2-y),\ 16(3-2x)y,\ xy^2,\ 16(3-x)\bigr).
\]
Notice that the entries of $W$ are simply the values of the five
expressions for $96T_i$ with $U$ replaced by $\diag(a,b,b)$.

For fixed $y$ the bounds are affine in $x$. It suffices to check
the two endpoint values listed in Table~\ref{tab:corners}. The
weights give equality at two corners of each rectangle.

\begin{table}[htbp]
\caption{Endpoint values for the two tree bounds. The first row
applies for $4/9\le y\le2/3$ and the second for $2/7\le y\le4/9$}%
\label{tab:corners}
\centering
\begin{tabular}{@{}ccc@{}}
\toprule
 & $x=27/40$ & $x=3/4$\\
\midrule
$\gamma_+\cdot W-112$ & $(-296+894y-507y^2)/20$ & $(9y-4)(2-3y)/2$\\
$\gamma_-\cdot W-285$ & $27(4-9y)(7y-2)/40$ & $3(20-34y-23y^2)/4$\\
\bottomrule
\end{tabular}
\end{table}

The factored entries are nonnegative on their respective intervals.
The other two are increasing and decreasing, respectively,
with minima $8/135$ and $7/27$ at $y=4/9$. On the respective
intervals this gives
\begin{equation}\label{treeends}
 96\gamma_+\cdot\vT\ge112,\qquad 96\gamma_-\cdot\vT\ge285.
\end{equation}

\subcase{Conflicting upper bounds from orientations}
For each weight vector in~\eqref{twog}, we split the weights between
the two orientation counts so that $\alpha_i\lambda_i=\gamma_i^2$.
Take $q=(3,3,5,1,8)$ and use~\eqref{budget} with
$\alpha_i=\gamma_iq_i$, $\lambda_i=\gamma_i/q_i$.
Under the swaps within sides and interchange of sides, the
partitions have seven orbits. We number them from zero, omitting
singleton blocks in the representatives.
\[
\begin{array}{c|rrrrrrr}
 j&0&1&2&3&4&5&6\\ \hline
 \text{representative}&\varnothing&01&02&01|23&02|13&012&0123\\
 \text{size}&1&2&4&1&2&4&1
\end{array}
\]
Write $E_j$ for the mean normalised quotient count in orbit $j$,
separately for each evaluation. If the link coefficients are $f,l$,
a matching on pairs of class $k=1,2$ gives
\[
 \mathcal M_k(f,l)=f^2E_0+2flE_k+l^2E_{k+2}.
\]
Write $(1,\psi)$ and $(r,s)$ for the coefficients of $\PP,\RR$.
By~\eqref{pairs}, $r=\eta+2\psi$ and $s=\psi^2$, where $\eta$
is the isolated-centre factor from Section~\ref{counts}.
The four-arm star of digons gives
\[
 Y=(\eta+4\psi)E_0+\psi^2(2E_1+4E_2)+4\psi^3E_5+\psi^4E_6 .
\]
If the middle link separates, each side becomes two digons in
series, contributing a factor of type $\RR$. If it joins, the two
centres coincide. Thus the original row is
$r\mathcal M_1(r,s)+sY$. The comparison rows are
\[
 \mathcal M_1(1,\psi),\quad \mathcal M_2(1,\psi),\quad \mathcal M_2(r,s),\quad E_0,\quad \mathcal M_1(r,s)+\psi Y .
\]
For example, the original acyclic row on $E_0,\ldots,E_6$ is
$(32,20,4,3,0,4,1)$. When $\sigma$ consists of the pair $01$ and
two singletons, the negative signs in~\eqref{signs} occur exactly
when the quotient identifies $0,1$. The coefficient is therefore
$64-2(20/2+3+4/2+1)=32$. Applying~\eqref{signs} to both original
rows gives the following coefficients per exterior partition before
normalisation.
\[
 A_*:\ (64,32,56,16,46,28,14),\qquad
 C_*:\ (64,224,584,784,2494,1396,3266).
\]
The two rows for $\alpha_\pm\cdot\vA$ are
\[
 (788,356,636,214,339,52,32),\qquad
 (2000,832,1602,434,915,228,132).
\]
Both partitions in class 1 refine the unique partition
in class 3. Thus $E_1-E_3\ge0$ for the acyclic evaluation.
Adding $10(E_1-E_3)$ to each acyclic sum changes its coefficient
row by $10(0,1,0,-2,2,1,-2)$. The resulting rows are bounded
entrywise by $788/64$ and $2000/64$ times the original acyclic row,
respectively.
For $15\lambda_+\cdot\vC$ and $6\lambda_-\cdot\vC$ we obtain
\begin{align*}
 &(-1388,-772,620,-1082,2155,2308,5408),\\
 &(-1136,-472,920,-800,2923,2362,5525).
\end{align*}
The maximum ratios to the original strong row are attained at
the last and penultimate entries, respectively. By nonnegativity
of the exterior weights and~\eqref{budget},
\begin{align*}
 96\gamma_+\cdot\vT&\le96\sqrt{\frac{788}{64}\frac{5408}{15\cdot3266}}<112,\\
 96\gamma_-\cdot\vT&\le96\sqrt{\frac{2000}{64}\frac{2362}{6\cdot1396}}<285.
\end{align*}
Squaring reduces the two strict inequalities to
$12\cdot197\cdot169<245\cdot1633$ and
$320\cdot1181<1083\cdot349$, with differences $569$ and $47$.
This contradicts~\eqref{treeends} in both cases and proves
Lemma~\ref{local}(2).

\section{Degree four and the proof of the main theorem}\label{quartic}

It remains to prove Lemma~\ref{local}(4). If every vertex of degree
four in $L$ has at least three $\PP$ links, then each receives at
least $3(5/18)+1/6=1$ by Section~\ref{allocation}.

Suppose a vertex $v$ of degree four has at least two $\RR$ arms.
Keep two such arms in full and label their terminals $2,3$. Keep
only the first digon on each remaining arm and label the exposed
terminals $0,1$. The resulting star has type $\PP\PP\RR\RR$.
Its four terminals are distinct. As in Section~\ref{cubic}, $L-v$
is connected and has minimum degree at least two. The underlying
exterior is a simple subdivision of $L-v$ with possibly some pendant
edges, so it contains a cycle. On a truncated arm $p_i$ denotes
the tree probability of the retained digon.

We compare the star with five replacements. The two independent
swaps in Lemma~\ref{swaps} leave only principal minors in the tree
counts. We choose the weights so that every minor of order at least
two has a negative coefficient in the weighted sum. Hadamard's
inequality will then give a lower bound for this sum, which we
compare with an upper bound from orientations.

\subsection{Five comparisons and the orientation bound}

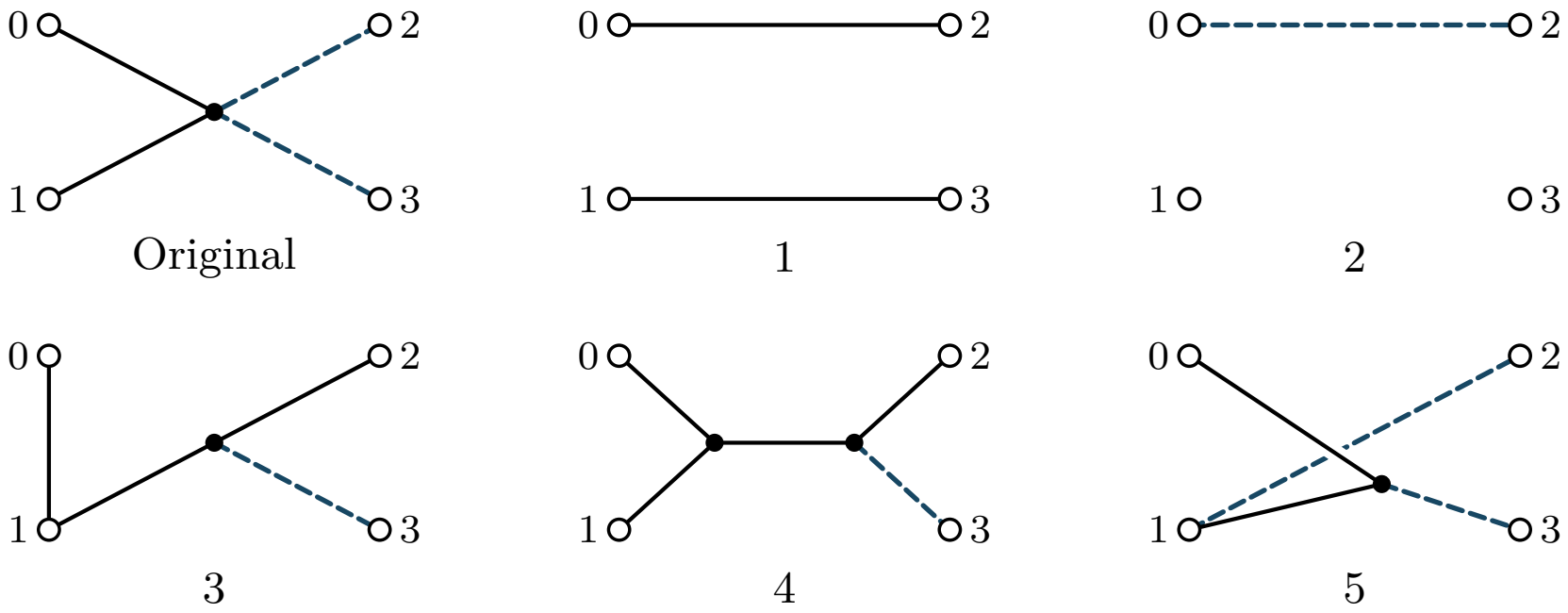
\begin{figure}[htbp]
\centering
\begin{tikzpicture}[mwgraph]
  \mwpanel{-4}{0}{Original}{
    \draw[mwP] (t0)--(v)--(t1);
    \draw[mwR] (t2)--(v)--(t3);
    \node[mwpoint] at (v) {};}
  \mwpanel{0}{0}{1}{\draw[mwP] (t0)--(t2) (t1)--(t3);}
  \mwpanel{4}{0}{2}{\draw[mwR] (t0)--(t2);}
  \mwpanel{-4}{-2.32}{3}{
    \draw[mwP] (t0)--(t1)--(v)--(t2);
    \draw[mwR] (v)--(t3);
    \node[mwpoint] at (v) {};}
  \mwpanel{0}{-2.32}{4}{\mwtwocentres{mwP}{mwR}}
  \mwpanel{4}{-2.32}{5}{
    \coordinate (c) at (.19,-.29);
    \draw[mwR] (t1)--(t2) (c)--(t3);
    \draw[mwP,preaction={draw=white,line width=3.5pt}] (t0)--(c);
    \draw[mwP] (t1)--(c);
    \node[mwpoint] at (c) {};}
\end{tikzpicture}
\caption{The four-arm star and its replacements, in the order of
the weights in~\eqref{qweights}. Solid lines denote $\PP$ links
and dashed lines $\RR$ links. Open circles are terminals and filled
discs are centres. The crossing in replacement 5 is not a vertex.}%
\label{fig:star}
\end{figure}

Write $Y_{ij;k}$ for a new centre with $\PP$ arms to $i,j$ and
an $\RR$ arm to $k$. A subscript on a single link denotes its ends.
Let $D$ have two centres joined by a $\PP$ link, the first with
$\PP$ arms to $0,1$, the second with a $\PP$ arm to $2$ and an
$\RR$ arm to $3$. The five replacements, in order, are
\[
 \PP_{02}\PP_{13},\qquad \RR_{02},\qquad
 \PP_{01}Y_{12;3},\qquad D,\qquad \RR_{12}Y_{01;3}.
\]
Each replacement uses at most six digons, with replacements~4
and~5 attaining equality (using the equal-size case
of~\eqref{eligiblebound}). We average each replacement in
Figure~\ref{fig:star} over the independent swaps of $0,1$ and $2,3$.

For these five comparisons take
\begin{equation}\label{qweights}
 \gamma=(64,40,4,4,5),\quad
 \alpha=(92,36,16,20,25),\quad \lambda=(223,223,5,4,5).
\end{equation}
Here $\alpha_i\lambda_i-5\gamma_i^2$ has entries $36,28,0,0,0$.
We will show $\alpha\cdot\vA\le61$ and $\lambda\cdot\vC\le165/13$.
Then~\eqref{budget} with $\lambda/5$ gives
\begin{equation}\label{qupper}
 (\gamma\cdot\vT)^2\le\frac{61\cdot33}{13}
 =\frac{2013}{13}<\left(\frac{112}{9}\right)^2 .
\end{equation}
The difference of the squares is
$(112/9)^2-2013/13=19/1053$, since $13\cdot112^2-81\cdot2013=19$.
Our aim on the tree side is therefore to prove
$\gamma\cdot\vT\ge112/9$.

Exchanging the pairs would interchange the two conductances of
the original star. We therefore use only the swaps within pairs.
The 15 partitions now have nine orbits. With singleton blocks
omitted, the representatives and sizes are
\[
\begin{array}{c|rrrrrrrrr}
 j&0&1&2&3&4&5&6&7&8\\ \hline
 \text{representative}&\varnothing&23&02&02|13&023&01&01|23&012&0123\\
 \text{size}&1&1&4&2&2&1&1&2&1
\end{array}
\]
As before, $E_j$ is the mean normalised quotient count in orbit
$j$, taken separately for $A$ and $C$. For instance, the coefficient
of $E_2$ is divided equally among the four cross pairs
in~\eqref{orbitrow}.
Use $(\psi,r,s,\eta)=(1,3,1,1)$ for $A$ and $(3,5,9,-1)$ for $C$.
By~\eqref{pairs}, the link factors are $1+\psi[ij]$ and $r+s[ij]$,
where a bracket identifies its listed terminals. In products make
all indicated identifications before averaging. For a star, choose
the joining arms and identify their ends, multiplying by $\eta$
if none joins. In particular
\[
 Y_{ij;k}=(\eta+2\psi)r+s+\psi^2r[ij]+\psi s([ik]+[jk])+\psi^2s[ijk].
\]
For $D$, separating the middle link gives
$(r+s[01])((\eta+\psi)r+s+\psi s[23])$. Joining it gives $\psi$ times
the star with arms $\PP\PP\PP\RR$.

Put $R_A=61A_*-\alpha\cdot\vA$ and
$R_C=(13C_*-\lambda\cdot\vC)/3$. Expanding the five comparisons
gives the following rows on $E_0,\ldots,E_8$.
\begin{align*}
 R_A&:\ (223,-35,-112,-117,41,-36,-36,72,0),\\
 R_C&:\ (-177,18,-431,-1074,918,22,-459,936,567),\\
 C_*&:\ (215,81,540,0,486,225,0,810,729).
\end{align*}
For example, only comparisons 1 and 5 contribute to $E_3$,
with coefficients $\psi^2$ and $\psi s^2$, respectively. In the acyclic
row of $R_A$ this gives $-92-25=-117$.
Now apply~\eqref{signs} and divide the exterior weights by
$A(X)$ or $C(X)$ as appropriate. In the same order of classes,
the coefficients per exterior partition are
\begin{align*}
 R_A&:\ (0,60,60,75,303,0,150,336,366),\\
 R_C&:\ (32,220,213/2,2179,151,192,1512,125,320),\\
 C_*&:\ (64,584,368,2116,1468,224,2044,856,3086).
\end{align*}
For instance, for $\sigma=023$ the negative strong signs occur
at the refinements of $\sigma$, giving
$320-2(-177+18-431/2+918/2)=151$ for $R_C$.
The first row is nonnegative, so $\alpha\cdot\vA\le61$.
The minimum ratio of the second row to the third is
$151/1468>4/39$. Hence $R_C\ge(4/39)C_*$ and
$\lambda\cdot\vC\le13-3(4/39)=165/13$, as required.

The two tight acyclic bounds explain the choice of the first
two entries of $\alpha$. Fix the last three entries and put
$s_0=\alpha_1+\alpha_2$. At $\varnothing$ and $01$ the ratios
of the coefficients of $\alpha\cdot\vA$ to those of $A_*$ are
$53+s_0/16$ and $45+s_0/8$. They agree at $s_0=128$.
Dividing $128$ in proportion to $64^2$ and $40^2$ and rounding
gives $92,36$. The least integer that can serve as both $\lambda_1$
and $\lambda_2$ is then $223$.

\subsection{A lower bound from the principal minors}

As in Section~\ref{double}, we use Lemma~\ref{swaps} to average the
tree counts. This time we choose coordinates adapted to the two
different arm conductances. In the notation of Section~\ref{response},
take the terminal potentials
\[
            (z_1+z_3,\,-z_1+z_3,\,z_2-2z_3,\,-z_2-2z_3),
\]
which parametrise all potentials modulo constants. The swaps of
$0,1$ and $2,3$ change the signs of $z_1$ and $z_2$, respectively.
The factors $h_i$ for the five replacements are
$(1,4,20,104,80)$. For instance, the two centres of $D$ give
$h_4=4(6\cdot5-2^2)$. For the original star, the weighted mean
of our four potentials is zero, so
\[
          M_*=\diag(4,2,12),\qquad h_*=16\cdot6=96 .
\]
To compare the principal minors on the same scale, put
$Q=M_*^{1/2}UM_*^{1/2}$. Since $\Lambda$ is positive semidefinite,
$0\preceq Q\preceq I$. As $M_*$ is diagonal,
$\det Q[S]=\det M_*[S]\det U[S]$. Hence Lemma~\ref{swaps} gives
\[
 96T_i=\sum_{S\subseteq\{1,2,3\}}
        h_i\frac{\det D_i[S]}{\det M_*[S]}\det Q[S].
\]
The coefficients of the principal minors of $Q$ are rational.
For example, $M_2$ is the outer product of $(1,-1,3)$ with itself.
For the two-centre comparison, eliminating the centre on side $01$
adds a link of conductance $2/3$ between each pair of its neighbours.
Eliminating the remaining centre gives
\[
 M_4-M_*=\frac1{13}
 \begin{pmatrix}0&0&0\\0&10&-12\\0&-12&-48\end{pmatrix}.
\]
Writing the entries of $D_i$ in the order $11,22,33,12,13,23$
gives the following five matrices.
\[
\begin{aligned}
 D_1&=(0,2,24,-4,0,0),      &D_2&=(-3,-1,-3,-1,3,-3),\\
 5D_3&=(26,4,-6,2,-18,-6), &13D_4&=(0,10,-48,0,0,-12),\\
 5D_5&=(5,-1,21,5,-15,-3).
\end{aligned}
\]
Table~\ref{tab:minors} gives the resulting coefficients.
For instance, the coefficient for $S=\{2,3\}$ in row 4 is
$104(-480-144)/(13^2\cdot2\cdot12)=-16$.

\begin{table}[htbp]
\caption{Coefficients $h_i\det D_i[S]/\det M_*[S]$ of $\det Q[S]$ in $96T_i$.
The last row is their sum with weights $\gamma_i$ from~\eqref{qweights}}%
\label{tab:minors}
\centering
\begin{tabular}{@{}crrrrrrrr@{}}
\toprule
$i\backslash S$ & $\varnothing$ & $1$ & $2$ & $3$ & $13$ & $23$ & $12$ & $123$\\
\midrule
$1$ & $1$ & $0$ & $1$ & $2$ & $0$ & $2$ & $-2$ & $-4$\\
$2$ & $4$ & $-3$ & $-2$ & $-1$ & $0$ & $-1$ & $1$ & $2$\\
$3$ & $20$ & $26$ & $8$ & $-2$ & $-8$ & $-2$ & $10$ & $-4$\\
$4$ & $104$ & $0$ & $40$ & $-32$ & $0$ & $-16$ & $0$ & $0$\\
$5$ & $80$ & $20$ & $-8$ & $28$ & $-8$ & $-4$ & $-12$ & $0$\\
\midrule
$\gamma$ & $1120$ & $84$ & $136$ & $92$ & $-72$ & $-4$ & $-108$ & $-192$\\
\bottomrule
\end{tabular}
\end{table}

The weights in~\eqref{qweights} meet two requirements. Besides
$\alpha_i\lambda_i\ge5\gamma_i^2$ on the orientation side, we need
nonpositive coefficients on the higher-order minors to use the
diagonal upper bounds. Since the last four entries of the weighted row are negative,
replacing each principal minor of order at least two by the product
of its diagonal entries gives a lower bound by Hadamard's
inequality. Writing $(a,b,d)$ for the diagonal of $Q$ gives
\begin{equation}\label{qdiag}
 96\gamma\cdot\vT\ge1120+84a+136b+92d-72ad-4bd-108ab-192abd .
\end{equation}

\subsection{Two quadratic inequalities for the four-arm star}

Let $x=2-p_0-p_1$, $y=2-p_2-p_3$ and $c=1-d$. On a truncated
arm the retained digon has probability $(1+p_{\RR})/2$.
Thus~\eqref{marg} gives $9/20<x\le4/5$ and $9/10<y<9/8$.
Since $0\preceq Q\preceq I$, it suffices to work on the box
\[
             \frac49\le x\le\frac45,\qquad
             \frac89\le y\le\frac98,\qquad 0\le c\le1 .
\]
To express the diagonal in terms of these variables, give the
arms conductances $q,q,r,r$, keeping their separating multiplicities
fixed. Eliminating the centre gives the response
\[
 M(q,r)=\diag\bigl(2q,2r,18qr/(q+r)\bigr).
\]
Indeed the mean potentials in the two pairs differ by $3z_3$ and
the conductance between the pairs is $2qr/(q+r)$.
The tree count is proportional to
$32(q+r)\det(\Lambda+M(q,r))$. By Section~\ref{current},
applying $q\partial_q$ and $r\partial_r$ to its logarithm at
$(q,r)=(2,1)$ gives
\[
 p_0+p_1=2/3+a+d/3,\qquad p_2+p_3=1/3+b+2d/3.
\]
For example, the three logarithmic derivatives of the diagonal
entries of $M$ with respect to $q$ are $1,0,1/3$ at this point.
Consequently
\[
                  a=1-x+c/3,\qquad b=1-y+2c/3 .
\]

Substitute in~\eqref{qdiag} and divide by $96$. The coefficient
of $c^3$ is $4/9$. Separating a nonnegative term gives
\[
  \gamma\cdot\vT-112/9\ge \Phi(x,y,c)+\tfrac49c(c-1/2)^2
                  \ge \Phi(x,y,c),
\]
where
\begin{align*}
 \Phi(x,y,c)={}&
 \left(\frac{73}{36}-\frac43x-\frac23y\right)c^2
 +\left(2xy-\frac23x-y-\frac49\right)c\\
 &\qquad-\frac{25}{8}xy+3x+\frac74y-\frac{13}{9}.
\end{align*}
For fixed $x,c$ the function is affine in $y$, so it suffices to
consider $y=8/9$ and $y=9/8$. The corresponding slopes in $x$ satisfy
\begin{align*}
 \Phi_x(x,8/9,c)&=(1-c)(2+12c)/9\ge0,\\
 \Phi_x(x,9/8,c)&=-\tfrac43(c-19/32)^2-35/768<0 .
\end{align*}
Thus for each $c$ it suffices to check two opposite corners.
At those corners the quadratics admit the decompositions
\begin{align*}
 324 \Phi(4/9,8/9,c)&=68(2c-1)^2+c^2>0,\\
 1440 \Phi(4/5,9/8,c)&=4(7c-5)^2+6(4c-3)^2+3(2c-1)^2+4>0 .
\end{align*}
Hence $\gamma\cdot\vT>112/9$, contradicting~\eqref{qupper}.
This proves Lemma~\ref{local}(4).

\begin{proof}[Proof of Theorem~\ref{main}.]
By Lemma~\ref{local}, the split in
Section~\ref{allocation} gives each vertex of $L$ at least one
unit. The total available is only $|V(L)|-1$. This contradiction
proves~\eqref{pure}. Section~\ref{reducepure}
now gives Proposition~\ref{gap}, and Section~\ref{ind} gives
Theorem~\ref{strong}. Apply it to each component of $G$.
Every component has an edge and no vertex of degree two,
so each has ratio strictly greater than one. Their product
is $\rho(G)$, as required.
\end{proof}

\section*{Acknowledgements}
The author acknowledges the influence of D.~D.~Goyal's ideas on the
two-terminal estimates, the local comparisons of spanning tree
probabilities and the expansion over terminal partitions.

\section*{Funding}
This research did not receive any specific grant from funding
agencies in the public, commercial, or not-for-profit sectors.

\section*{Declaration of competing interest}
The author declares no financial or non-financial competing interests.

\section*{Author contributions}
Jungang Chen is the sole author and is responsible for the
mathematical arguments and the manuscript.

\section*{Data and code availability}
No external data or supplementary files are required; all comparison
weights and identities used in the proof are contained in the
article.

\section*{Declaration of generative AI and AI-assisted technologies
in the manuscript preparation process}
During the preparation of this work the author used
Pharos~\cite{Pharos} (with OpenAI's GPT-6 Astra Pro) and OpenAI
Codex (GPT-6) to assist with parts of the mathematical arguments,
numerical searches for comparison weights, calculation checks,
literature checks, English editing, and the TikZ code for
Figures~\ref{fig:series}--\ref{fig:star}. After using these tools,
the author reviewed and edited the content as needed and takes full
responsibility for the content of the published article.

\begingroup
\urlstyle{same}
\small
\setlength{\bibsep}{3pt plus .5pt minus .5pt}

\endgroup

\end{document}